\documentclass[12pt,oneside]{article}

\usepackage[a4paper,margin=1in]{geometry}
\usepackage[T1]{fontenc}
\usepackage{lmodern}
\usepackage{amsmath,amssymb,amsthm,mathtools}
\usepackage{bm}
\usepackage{enumitem}
\usepackage{booktabs,graphicx,flafter}
\usepackage{cite}
\usepackage[protrusion=false]{microtype}
\usepackage[hidelinks,linktoc=all,bookmarksnumbered=true,hyperfootnotes=false]{hyperref}
\hypersetup{
  pdfauthor={Jian Li and Shaojie Yang},
  pdftitle={Unstable spectra of near-extreme Stokes waves across all Floquet exponents}
}
\usepackage[capitalize,noabbrev]{cleveref}

\crefname{figure}{Fig.}{Figs.}
\Crefname{figure}{Fig.}{Figs.}

\numberwithin{equation}{section}
\newtheorem{theorem}{Theorem}[section]
\newtheorem{proposition}[theorem]{Proposition}
\newtheorem{lemma}[theorem]{Lemma}
\newtheorem{corollary}[theorem]{Corollary}

\setlist[enumerate,1]{align=left,leftmargin=*,labelindent=0pt}
\allowdisplaybreaks[2]

\newcommand{\ds}{\mathcal D}
\newcommand{\HH}{\mathcal H}
\newcommand{\RR}{\mathcal R}

\newcommand{\R}{\mathbb R}

\newcommand{\Z}{\mathbb Z}
\newcommand{\Res}{\operatorname{Re}}
\newcommand{\Imm}{\operatorname{Im}}
\newcommand{\av}[1]{\langle #1\rangle}
\newcommand{\ip}[2]{\langle #1,#2\rangle}
\newcommand{\norm}[1]{\lVert #1\rVert}
\newcommand{\dD}{\,\mathrm d}
\newcommand{\ii}{\mathrm i}

\newcommand{\sgn}{\operatorname{sgn}}
\newcommand{\diag}{\operatorname{diag}}
\newcommand{\dist}{\operatorname{dist}}
\newcommand{\pv}{\operatorname{pv}}

\newcommand{\eps}{\varepsilon}
\newcommand{\one}{\mathbf 1}

\newcommand{\p}{\partial}
\newcommand{\half}{\tfrac12}
\newcommand{\namedref}[2]{\hyperref[#2]{#1~\ref*{#2}}}

\title{\vspace{36pt}Unstable spectra of near-extreme Stokes waves\\
       across all Floquet exponents}
      \author{Jian Li$^{a}$,~~ Shaojie Yang$^{b}$%
\thanks{Corresponding authors: jianli\_jakura@163.com (Jian Li);
shaojieyang@kust.edu.cn (Shaojie Yang)}\\[1ex]
\small $^a$Institute for Advanced Study, Shenzhen University,\\
\small Shenzhen, Guangdong 518060, China\\[1ex]
\small $^b$Department of Mathematics, Faculty of Science, Kunming University of Science and Technology,\\
\small Kunming, Yunnan 650500, China} 
\date{}

\begin{document}
\maketitle

\vspace{2em}
\begin{abstract}
When a deep-water Stokes wave approaches its greatest height, computations show that the fastest periodic and antiperiodic disturbances grow at nearly equal rates. We explain why this agreement extends to longitudinal disturbances of every Floquet exponent. Let $q_0$ be the relative fluid speed at the crest, with gravity and wave number normalized to one. Rescaling the linearized equations near one crest leads to a spectral problem on the line. We prove that the rescaled temporal eigenvalues $\alpha=q_0\lambda$ converge locally in the open right half-plane to the unstable spectrum of this problem, uniformly in the Floquet exponent. For any fixed $h>0$ such that the line $\Res\alpha=h$ misses the limiting spectrum, a uniform frequency bound ensures that the eigenvalue counts to the right of this line eventually agree, with algebraic multiplicities. The limiting operator has infinitely many positive real eigenvalues accumulating at zero. The maximal growth rate and every growth rate of fixed rank are asymptotic to positive multiples of the inverse square root of the steepness deficit, uniformly in the Floquet exponent. For a simple unstable limiting eigenvalue we determine the phase dependence of $\lambda$ through order $q_0^5$. The shortest growth time is asymptotic to a constant multiple of $\sqrt{R_c/g}$, where $R_c$ is the radius of curvature at the crest and $g$ is gravitational acceleration.
\end{abstract}

\clearpage
\setcounter{tocdepth}{2}
\pdfbookmark[1]{Contents}{contents}
\tableofcontents
\clearpage

\section{Introduction}

In the computations of Longuet-Higgins and Dommermuth \cite{ld}, a small disturbance at the crest of a steep gravity wave led to overturning. When its sign was reversed, the wave subsided and then recovered nearly its original height. The two disturbances had the same linear growth rate. On a periodic wave a disturbance may repeat from crest to crest or alternate in sign. Computations in deep water \cite{pnas,jfm} show that either disturbance can grow faster, depending on the steepness of the wave. Near the wave of greatest height both rates increase rapidly, yet their difference becomes remarkably small. This raises the question of how the growth rate depends on the phase shift between successive crests.

In a wave group, a crest may remain steep for only a short time. In the computations of Banner et al.\ \cite{banner}, crests slowed down near their greatest height. Some broke and others accelerated again. Modulation can lead to breaking in sufficiently steep wave trains \cite{iafrati}. Here we study disturbances concentrated near the crest of an already steep wave \cite{lc,lcf,ld,mansar}. The motion of a fluid particle near such a crest suggests a natural time scale for their growth. Take the gravitational acceleration and the wave number to be one, and let $q_0$ be the fluid speed at the crest relative to the wave. At the crest of the extreme wave the fluid is at rest in the moving frame and the free surface has a corner of $120^\circ$ \cite{aft}. For a constructive existence proof see Fraenkel \cite{fraenkel}. On a smooth wave Bernoulli's law gives a doubling of the squared relative speed over a vertical drop of only $q_0^2/2$. A particle moving at a speed of order $q_0$ takes a time of order $q_0$ to travel a distance of order $q_0^2$. We shall see that the unstable modes on this time scale are governed, for every Floquet exponent, by the same spectral problem on the line.

\subsection{The maximal growth rate}

Longuet-Higgins and Cleaver \cite{lc} related the growth rate of a crest mode to the crest curvature. Matching the crest flow to the outer flow, Longuet-Higgins, Cleaver and Fox \cite{lcf} predicted an inverse square root law in the steepness deficit for this mode. The numerical values were later revised \cite{ld}. For the first crest instability Longuet-Higgins and Tanaka \cite{lt} found $q_0\lambda_1\simeq0.0621$.

Write $s$ for the ratio of wave height to wavelength and $s_{\rm lim}$ for its limiting value. The computations of Korotkevich et al.\ \cite{klsd} suggest that the first three squared co-periodic growth rates vary as $(s_{\rm lim}-s)^{-1}$. Korotkevich and Prokofiev \cite{fourth} computed the growth rate of the fourth mode for two waves beyond its threshold. Deconinck, Dyachenko and Semenova \cite{jfm} conjectured that the maximal growth rate diverges as the wave approaches its greatest height. A single diverging growth rate would prove this. To determine the leading term of the maximum we must control the entire unstable spectrum.

We consider the two-dimensional irrotational motion of an incompressible fluid of infinite depth under gravity. There is no surface tension and no current at depth. The Stokes waves under consideration are smooth, travel at speed $c>0$ and have no stagnation points. Each free surface is a graph with one crest per period, symmetric about the crest and strictly decreasing from crest to trough. We follow these waves as $q_0\to0$. In the moving frame the two surface components of a longitudinal normal mode with time dependence $\mathrm{e}^{\lambda t}$ satisfy
\begin{equation}\label{e:floquet}
 f(x+2\pi)=\mathrm{e}^{2\pi\ii\mu}f(x),\qquad \mu\in\R/\Z ,
\end{equation}
where $x$ is the horizontal coordinate and $f$ denotes either the surface displacement or the variation of the potential. Periodic and antiperiodic disturbances correspond to $\mu=0$ and $\mu=1/2$, respectively. Dyachenko and Semenova \cite{quasi} used the Fourier--Floquet--Hill method to compute the spectrum for quasiperiodic disturbances. For a given wave we denote by $\Sigma_\mu$ the spectrum of \eqref{e:spec} subject to \eqref{e:floquet} and put
\[
 \Gamma_\mu=\sup_{\lambda\in\Sigma_\mu}\Res\lambda,\qquad
 \Gamma=\sup_{\mu\in\R/\Z}\Gamma_\mu .
\]

Even exact counts in every fixed rectangle in the open right half-plane could miss modes with $q_0\Res\lambda\ge h>0$ and $q_0|\Imm\lambda|\to\infty$. These might be the fastest growing modes. A uniform frequency bound rules out this possibility (see \namedref{Lemma}{l:high}). Together with convergence of the spectral projections (see \namedref{Proposition}{p:proj}), it gives the following result.

\begin{theorem}\label{t:main}
There is a constant $\kappa_*>0$, independent of the Floquet exponent, such that
\begin{align}
 \lim_{q_0\to0}\sup_\mu\left|q_0\Gamma_\mu-\kappa_*\right|&=0,\label{e:prefactor}\\
 \lim_{s\uparrow s_{\rm lim}}\sup_\mu
     \left|\sqrt{s_{\rm lim}-s}\,\Gamma_\mu-\frac{\kappa_*}{2\sqrt\pi}\right|&=0.
 \label{e:main}
\end{align}
For every wave sufficiently close to the extreme wave, the supremum defining $\Gamma$ is attained. In particular,
\begin{equation}\label{e:equiv}
 \Gamma\sim\frac{\kappa_*}{q_0}
       \sim\frac{\kappa_*}{2\sqrt{\pi(s_{\rm lim}-s)}}.
\end{equation}
\end{theorem}

Thus \eqref{e:equiv} gives the rate of divergence in conjecture~(ii) of Deconinck, Dyachenko and Semenova \cite{jfm}, and \eqref{e:prefactor} holds even when $\mu$ varies with the wave. As $q_0$ decreases from $0.064$ to $0.032$, the largest rate computed over nine exponents rises from about $0.96$ to $1.94$ (Table~\ref{tab:dense}). The computed difference $\Gamma_0-\Gamma_{1/2}$ changes from about $-3.1\times10^{-6}$ to $6.5\times10^{-7}$ (Table~\ref{tab:shape}, $D_{192}/q_0$). The leading term explains the near doubling of the growth rate but leaves the sign of this small difference undetermined.

Restoring the gravitational acceleration $g$ and the wave number $k$, we find that the shortest time in which a normal mode grows by a factor of $\mathrm{e}$ is
\[
 \frac{1}{\Gamma_{\rm phys}}
 \sim\frac{q_{0,\rm phys}}{g\kappa_*}
 \sim\frac{2\sqrt{\pi(s_{\rm lim}-s)}}{\kappa_*\sqrt{gk}} .
\]
This time is a vanishing fraction of the wave period. In terms of the radius of curvature $R_{c,\rm phys}$ at the crest, it is asymptotic to a constant multiple of $\sqrt{R_{c,\rm phys}/g}$ (\namedref{Corollary}{c:radius}). Even a crest that remains steep for only part of a period may therefore allow appreciable amplification.

As the two disturbances in \cite{ld} illustrate, the growth time alone gives no criterion for breaking. Directional spreading can change forward overturning into upward jetting \cite{mcallister}. Li, Wu and Yang \cite{lwy} discuss computations in which the region of high kinetic energy shifts from the crest into a plunging jet. At sea, Melville and Matusov \cite{melville} measured the length of breaking fronts per unit area as a function of their speed.

\subsection{The number of rapidly growing modes}

For small-amplitude waves, Berti, Maspero and Ventura described the Benjamin--Feir spectrum near zero for small Floquet exponents in deep water \cite{bmv} and in finite depth \cite{bmvfd}. Tanaka \cite{tanaka} found numerically that co-periodic instabilities set in at the first two energy extrema. Under the hypotheses of Dyachenko and Pelinovsky \cite{dp}, zero has algebraic multiplicity at least six in the co-periodic problem precisely when the derivative of the energy with respect to wave speed vanishes. Dyachenko, Marangell and Pelinovsky \cite{dmp} give criteria and normal forms for four bifurcations of spectral bands near zero.

Successive instabilities could still leave all but one growth rate bounded. To count modes growing on the time scale $q_0$, we place the threshold at $\Res\lambda=h/q_0$, which tends to infinity for each fixed $h>0$. Write $\alpha=q_0\lambda$. In the conformal coordinate the rounded part of the crest has width of order
\begin{equation}\label{e:delta}
 \delta=\frac{q_0^3}{3c}.
\end{equation}
After magnification by $1/\delta$, the neighboring crests lie at distances $2\pi/\delta$ on either side. The limiting operator $\mathcal A_*$ on the line is given by \eqref{e:travel} with the limiting coefficients and is independent of $\mu$. Take a simple closed, piecewise smooth contour in the open right half-plane which avoids $\sigma(\mathcal A_*)$. Inside the contour the rescaled eigenvalues converge with algebraic multiplicity, uniformly in $\mu$ (see \namedref{Proposition}{p:proj}). The frequency bound allows us to count them in the whole half-plane $\Res\alpha>h$.

Let $N_{\delta,\mu}(h)$ and $N_*(h)$ denote these counts for the rescaled wave problem and for $\mathcal A_*$, respectively, with algebraic multiplicities. Write $\Gamma_{\mu,j}$ for the $j$th largest positive real part in $\Sigma_\mu$ whenever it exists, repeating equal real parts according to multiplicity.

\begin{theorem}\label{t:rank}
The spectrum of $\mathcal A_*$ in the open right half-plane is discrete and $N_*(h)<\infty$ for every $h>0$. Its spectral bound is attained and equals the constant in \cref{t:main},
\[
 \kappa_*=\max_{\alpha\in\sigma(\mathcal A_*)}\Res\alpha .
\]
\begin{enumerate}[label=\textup{(\roman*)},itemsep=5pt]
\item For some constants $a>0$ and $C$,
\begin{equation}\label{e:linecount}
 \#\{\alpha\in\sigma(\mathcal A_*)\cap\R:\alpha>h\}
       \ge a\log(1/h)-C,\qquad 0<h<1 ,
\end{equation}
with algebraic multiplicities. In particular, infinitely many distinct positive real eigenvalues accumulate at zero.
\item If the line $\Res\alpha=h>0$ contains no point of $\sigma(\mathcal A_*)$, then
\begin{equation}\label{e:count}
 N_{\delta,\mu}(h)=N_*(h)
\end{equation}
for all Floquet exponents and all sufficiently small $\delta$.
\item Denote the positive real parts of the spectrum of $\mathcal A_*$, repeated according to algebraic multiplicity, by $\kappa_1=\kappa_*\ge\kappa_2\ge\cdots\downarrow0$. For each fixed $j$, $\Gamma_{\mu,j}$ exists for all $\mu$ when $q_0$ is sufficiently small, and
\begin{equation}\label{e:rank}
 q_0\Gamma_{\mu,j}\longrightarrow\kappa_j,\qquad
 \sqrt{s_{\rm lim}-s}\,\Gamma_{\mu,j}\longrightarrow\frac{\kappa_j}{2\sqrt\pi}
\end{equation}
uniformly in $\mu$.
\end{enumerate}
\end{theorem}

For any prescribed $j$, we can choose $h$ so small that \eqref{e:linecount} gives at least $j$ real eigenvalues above $h$ and the line $\Res\alpha=h$ misses the limiting spectrum. With $h$ now fixed, we take $q_0$ small enough for \eqref{e:count} to hold for every phase. This count includes oscillatory modes. In \eqref{e:rank} we order the growth rates anew on each wave, allowing individual modes to exchange places as the steepness varies.

The reversal in Table~\ref{tab:shape} raises a more delicate question. Deconinck, Dyachenko and Semenova \cite{jfm} conjectured that beyond the first maximum of the Hamiltonian the fastest growth occurs at $\mu=0$ or $\mu=1/2$, with infinitely many exchanges of dominance as the extreme wave is approached. The common leading term cancels when we compare two Floquet exponents on the same wave. Near an isolated unstable eigenvalue of $\mathcal A_*$ of algebraic multiplicity $m$, the two sets of rescaled eigenvalues have Hausdorff distance $O(q_0^{6/m})$ (see \cref{t:bands}). This estimates the width of the contracting spectral curves observed in \cite{pnas}. For $m=1$, let $\lambda_\mu$ denote the corresponding eigenvalue in the original time variable. We obtain (see \namedref{Corollary}{c:shape})
\[
 \lambda_\mu-\lambda_0
   = C q_0^5\mu(1-\mu)+o(q_0^5),\qquad 0\le\mu\le1 ,
\]
uniformly in $\mu$. The coefficient $C$ may vanish.

Suppose that the rightmost point of the limiting spectrum is unique, real and algebraically simple and that the integral $\mathcal I$ in \namedref{Corollary}{c:shape} is nonzero. Then \eqref{e:selection} gives a fixed, nonzero sign for $\Gamma_{1/2}-\Gamma_0$ sufficiently near the extreme wave. Under the same assumptions every maximizing exponent tends to $1/2$ if $C>0$ and to $0$ modulo one if $C<0$. This leaves open the exact maximizing phase on each wave. Infinitely many exchanges approaching the extreme wave would require at least one of the assumptions to fail. Whether they hold is unknown. Neither main theorem requires them.

For the broader question of stability at large amplitude we refer to \cite{berti}. Throughout this paper we linearize about smooth waves. The limit describes their spectra in the region $q_0\Res\lambda\ge h>0$ and does not require a linearization about the singular wave itself.

\subsection{Main difficulties in the proof}

On the scale of the rounded crest the adjacent crests recede to infinity. One would therefore expect the limiting problem to be independent of the Floquet exponent. There are several difficulties in making this argument apply to the largest growth rates.

\begin{enumerate}[label=\textup{(\roman*)},itemsep=5pt]
\item \emph{The shape of the crest and the height of the wave.}
The limiting angle determines the slope on either side of the corner. It leaves undetermined the shape of the smooth tip on the scale $\delta$ of \eqref{e:delta}. Two sequences of smooth waves could, in principle, give the same corner and different rounded profiles, hence different limiting operators. There is also a difficulty at the trough. By Bernoulli's law,
\[
 4\pi s=q(\pi)^2-q_0^2,
\]
where $q(\pi)$ is the relative speed at the trough. A change of order $q_0^2$ in $q(\pi)^2$ would affect the constant in \eqref{e:main}. Even an error $o(q_0^2)$ in comparing a smooth wave with the extreme wave need not be small enough to order two nearby smooth waves by their steepness.

\item \emph{Counting eigenvalues far from the origin.}
The Morse index of the steady wave increases without bound \cite{bdt,shar}. To obtain \eqref{e:linecount}, however, we need information about the time-dependent problem at a spectral parameter $L=h/q_0$ which itself tends to infinity. At the crest the term multiplying either unknown in the transport operator of \eqref{e:spec} is
\[
 L\,\frac{c}{q_0^2}=\frac{h}{3\delta}.
\]
It is of the same order in $\delta$ as differentiation across the crest. There is a further obstacle to counting by a quadratic form. Reflection makes the periodic problem symmetric for real $L$, but the resulting form already has infinitely many negative directions in the absence of the crest potential.

\item \emph{The influence of the neighboring periods.}
The multiplier $|D|$ in the Dirichlet--Neumann operator couples each period to all its translates. The contribution of the $n$th translate carries the factor $\mathrm{e}^{2\pi\ii n\mu}$. Near the crest one can exploit the large distance to the other periods. Near either end of the interval the same argument fails, since a translate of the opposite end is arbitrarily close. Local convergence of the wave profiles gives no information about how much of an eigenfunction might be concentrated there.

\item \emph{Ordering by growth rate.}
Two eigenvalues may exchange their order in \eqref{e:rank} without ever meeting in the complex plane. A pair of nonreal eigenvalues, for instance, can pass to the right of a real eigenvalue. What is needed is the total algebraic multiplicity on one side of a vertical line, uniformly as both the phase and the wave vary.

\item \emph{Large temporal frequencies.}
The bound on $q_0\Res\lambda$ leaves the temporal frequency $|\Imm\alpha|$ unrestricted. For large $|\alpha|$ the transport term can nearly cancel the time derivative. We must exclude rapidly oscillating modes which retain a positive growth rate on the rescaled time interval.
\end{enumerate}

\subsection{Outline of the proof}

We first construct modes with positive real eigenvalues for periodic disturbances, for which reflection about the crest is available. We transfer their count to the line and then use the limiting spectrum to count growing modes for every Floquet exponent.

\begin{enumerate}[label=\textup{(\arabic*)},itemsep=5pt]
\item In \cref{sec:wave} we adapt the Taylor sign identity of Kinsey and Wu \cite{kw} to the periodic problem. Formula \eqref{e:pressure} expresses $q^2 V$ as one plus a nonnegative integral. Integrating where the relative speed has at least doubled gives the required lower bound near the crest. With $V$ as weight, the coupling terms cancel in the energy identity. Green's identity and cancellation of the lateral boundary terms give $|\Res\lambda|\lesssim q_0^{-1}$ for every phase.

\item We compare two smooth waves directly in \cref{sec:height}. The proof of \eqref{e:compare} uses convexity of the extreme profile away from the crest, dilation invariance of the limiting equation at intermediate distances and the pressure inequality at the rounded tip. At the trough the error in \eqref{e:secant} is proportional to the difference of the squared crest speeds, however close the waves are. Hence $s$ increases strictly as $q_0$ decreases near the limit and
\[
 4\pi(s_{\rm lim}-s)=q_0^2+O_\eps(q_0^{3-\eps}),\qquad 0<\eps<1 .
\]
The leading term agrees with Longuet-Higgins and Fox \cite{fox}. At the crest the comparison gives the matching condition \eqref{e:match} at infinity which singles out the limiting profile.

\item Reflection reduces the periodic problem in \cref{sec:index} to a family of symmetric forms. We calculate the relative Morse index by subtracting the negative index of the reference form in each Fourier truncation. We use the stabilization argument of Fitzpatrick, Pejsachowicz and Recht \cite{fpr}. The translation mode controls the odd functions. To obtain additional negative directions we take even test functions on disjoint pairs of intervals of equal logarithmic length near the crest. At each crossing its change is at most the dimension of the kernel. This gives at least $a\log(1/h)-C$ real periodic eigenvalues above $2h/q_0$, counted geometrically, for small $h$ and sufficiently small $q_0$.

\item In \cref{sec:limit} we use travel time from the crest in units of $q_0$ as the spatial coordinate $y$. Transport becomes $\p_y$ in both equations. For $\Res\alpha\ge h$, interpolation bounds the potential component of a normalized eigenfunction by $\norm{w}_2=O_h(|\alpha|^{-1/2})$. Weighting the energy near the crest by $C(y)^{-1/2}$ eliminates the derivative of the coefficient $C$ in \eqref{e:travel}. A cross term cancels the remaining transport contribution. The resulting identity in \namedref{Lemma}{l:high} rules out arbitrarily large $|\alpha|$.

\item In the contour integral for the Riesz projection the part of \eqref{e:inv} independent of $C$ integrates to zero. The decay of $C$ controls the tails of the remaining terms. On bounded intervals the sum over neighboring periods converges uniformly in the phase. Local compactness then gives norm convergence of the projections after extension by zero (\namedref{Proposition}{p:proj}), hence equality of their ranks.

The frequency bound allows one rectangle to enclose all eigenvalues to the right of an admissible line, proving \eqref{e:count}. Small disjoint disks about the real limiting eigenvalues in $[2h,\infty)$ contain all the scaled real periodic eigenvalues above $2h$ for small $\delta$. Their total limiting rank gives \eqref{e:linecount}. Taking admissible lines on either side of $\kappa_j$ gives \eqref{e:rank}, including ties.

\item In \cref{sub:bands} we subtract the kernels for two phases on the same wave. The central period cancels in \eqref{e:bandimages}. Weighted estimates control the ends of the interval. Near the crest the inverse square kernel contributes a factor of order $\delta^2/n^2$ from the $n$th translate. For a simple eigenvalue the Fourier sum over $n\ne0$ gives the factor $\mu(1-\mu)$ relative to the periodic case. In the original time variable the resulting scale is $\delta^2/q_0$ of order $q_0^5$.
\end{enumerate}

In \cref{sec:num} we describe the discretization of the wave and of the linearized equations. We then compare the growth rates, the number of modes above a prescribed threshold and the differences between phases on successively finer grids.

\section{The linearized water wave problem}\label{sec:wave}

\subsection{The equations at the free surface}
In a frame moving to the right at speed $c$, let $y=\eta(x,t)$ be the free surface and let $\phi(x,y,t)$ be the velocity potential of the fluid in the laboratory frame, expressed in the moving coordinates. The potential is harmonic below the surface and its gradient tends to zero at depth. With a suitable choice of the additive function of time in $\phi$, the boundary conditions on $y=\eta(x,t)$ are
\[
 \eta_t=(c-\phi_x)\eta_x+\phi_y,\qquad
 \phi_t-c\phi_x+\tfrac12|\nabla\phi|^2+\eta=0 .
\]
For the steady wave write $U$ and $B$ for the traces of $\phi_x$ and $\phi_y$. We choose the vertical datum so that the relative speed $q$ satisfies $q^2=(c-U)^2+B^2=c^2-2\eta$.

Let $z$ map the lower half-plane $v<0$ conformally onto the fluid domain, with $z'\to1$ at depth and $z(u+2\pi)=z(u)+2\pi$. On the boundary write $z(u)=X(u)+\ii Y(u)$, so that $Y(u)=\eta(X(u))$. We put the crest at $X(0)=0$ and use a prime for differentiation in $u$. Since the free surface is a streamline, the complex potential of the relative flow in the lower half-plane has derivative $-c$. Hence
\[
 (U-c,B)=-\frac{q^2}{c}(X',Y'),\qquad
 X'^2+Y'^2=\frac{c^2}{q^2},\qquad X'=1+\ds_{\rm per}Y .
\]
Here $\ds=|D|$, $D=-\ii\p_u$, has symbol $|k|$ on the frequencies $k\in\Z+\mu$ of the functions satisfying \eqref{e:floquet} in $u$. The subscript $\mathrm{per}$ indicates $\mu=0$, in which case we set the inverse of $\ds$ equal to zero on constants.

The last two identities also give a scalar equation for the steady wave. The analytic function $c^2/z'$ tends to $c^2$ at depth and has boundary values $(c^2-2Y)\overline{z'}$. Its imaginary part on the boundary is $(Y^2-c^2Y)'$, so its real part is $c^2+\ds_{\rm per}(Y^2-c^2Y)$. Equating this to $(c^2-2Y)X'$ yields the Babenko equation
\begin{subequations}
\begin{equation}\label{e:babenko}
 c^2\ds_{\rm per}Y-Y-Y\ds_{\rm per}Y-\half\ds_{\rm per}(Y^2)=0,
\end{equation}

\noindent which is the gravity wave equation of Buffoni, Dancer and Toland \cite{bdtreg}, with squared Froude number $c^2$.

Let $\psi$ denote the trace of $\phi$ on the free surface and let $\zeta,\dot\psi$ denote the variations of $\eta,\psi$. The variation of the potential at a fixed point of the undisturbed surface is $w=\dot\psi-B\zeta$, Alinhac's good unknown \cite{bfm}. To see why this combination enters the kinematic condition, recall the shape derivative of the Dirichlet--Neumann operator \cite{bfm},
\[
 G'(\eta)[\zeta]\psi=-G(\eta)(B\zeta)-\p_x(U\zeta).
\]
Thus the variation of $G(\eta)\psi$ is $G(\eta)w-\p_x(U\zeta)$. Linearizing the two boundary conditions gives
\[
 \zeta_t=\p_x((c-U)\zeta)+G(\eta)w,\qquad
 w_t=(c-U)w_x-\big(1+(U-c)B_x\big)\zeta .
\]
Here $G(\eta)\psi=(\phi_y-\eta_x\phi_x)|_{y=\eta}$ and $B_x$ differentiates the surface trace. The shape derivative above also follows directly from $\phi_{yy}-\eta_x\phi_{xy}=-U_x$ on the surface. In the second boundary condition, the coefficient of $-\zeta$ is the negative vertical derivative of the pressure $P_{\rm fl}$ at unit density, by the vertical Euler equation and $(U-c)\eta_x=B$. For this linearization in deep water see \cite{bmv}.

Under the conformal map the normal derivative acquires the boundary scale factor. Thus $X'G(\eta)w=\ds w$, as in the flattening of the periodic problem in \cite{bmv}. The derivative in the first boundary condition acts on the product $(c-U)\zeta$. We take this product as the unknown $r$ and write
\begin{equation}\label{e:coeff}
 b=\frac{c-U}{X'}=\frac{q^2}{c},\qquad m=\frac1b,\qquad
 V=\frac{1-bB'}{X'b^2}.
\end{equation}
\end{subequations}
Thus $mr=X'\zeta$, and the two equations for a normal mode become
\begin{equation}\label{e:spec}
 (\lambda m-\p_u)r=\ds w,\qquad (\lambda m-\p_u)w=-Vr.
\end{equation}
For $\mu=0$ and $\lambda\ne0$ these equations enforce $\int mr=0$ and determine the constant part of $w$. We keep both constant modes.

An integral in $u$ without limits is over $(-\pi,\pi)$. We use the mean $\av f=(2\pi)^{-1}\int f$, the inner product $\ip f g=\int\overline f g$ and the seminorm $|f|_{\ds}^2=\ip f{\ds f}$. We write $L^2_\mu$ and $H^s_\mu$ for the spaces with Floquet condition \eqref{e:floquet}, defined by the frequencies $\Z+\mu$.

For each fixed smooth profile we take the realization on $(L^2_\mu)^2$ with domain $(H^1_\mu)^2$. The principal part of the pencil in \eqref{e:spec} has diagonal $-\p_u$ and upper entry $-\ds$. Its Fourier symbol has inverse $O(|k|^{-1})$ for $k\ne0$ and equal nullity and conullity at zero. The other terms are compact from the domain to the base space. This gives index zero, and iteration gives smooth kernel vectors. 
The same kernels result on $L^2_\mu\times H^{1/2}_\mu$ with domain $H^1_\mu\times H^{3/2}_\mu$, where the off-diagonal terms are relatively compact. At a fixed smooth wave the two realizations also have the same Jordan chains. Indeed the inhomogeneous term in the pencil equation for a successive vector is $m$ times the preceding smooth vector, up to sign. The same elliptic bootstrap gives smoothness inductively. The estimate \eqref{e:upper} below gives a real point off the kernel set. Index zero gives invertibility there, hence compact resolvent. 

In the Bloch decomposition we remove the factor $\mathrm{e}^{\ii\mu u}$, replacing $\p_u$ by $\p_u+\ii\mu$ and $\ds$ by $|D+\mu|$ on periodic functions \cite{bmv}. The resulting pencil varies continuously in the domain-to-base norm since $\big||k+\mu|-|k+\nu|\big|\le|\mu-\nu|$. The union of fiber spectra is closed on bounded sets and agrees with the spectrum of the direct integral. Off that union the inverses are uniformly bounded by compactness of the parameter circle. At a fiber eigenvalue one obtains approximate eigenvectors by concentrating the quasi-momentum at that fiber.

We shall use one particular solution of the linearized equations. Translation of the wave gives $(r,w)=(-B,U)$ at $\lambda=0$. Elimination of the nonconstant part of $U$ gives
\begin{equation}\label{e:translation}
 (\ds_{\rm per}-V)B=0 .
\end{equation}

\subsection{Uniform bounds at the crest}
In order to estimate the growth of a disturbance, we need bounds on the two even coefficients $b$ and $V$ that hold up to the crest. We write $f\lesssim g$ if $f\le Cg$ with a constant independent of the wave near the extreme limit and of the Floquet exponent. Constants in the two-sided estimates below have the same uniformity. The letter $C$ denotes a positive constant, not necessarily the same at each occurrence; when used in a two-sided estimate it can be taken to be at least one. Put $d=\delta+|u|$ for $|u|\le\pi$, extended periodically. Define $\theta=-\arctan(Y'/X')$ on the descending face and extend it oddly. Then $B=q\sin\theta$ and
\begin{equation}\label{e:F}
 F=\frac{q^3}{3c}=\delta+\int_0^u\sin\theta(t)\dD t,\qquad
 c^2=3\exp\av{\log F}.
\end{equation}
Indeed, $Y'=-(c/q)\sin\theta$ and the mean of $\log|z'|=\log(c/q)$ is zero by the normalization at depth. Here the periodic analytic logarithm exists because the conformal derivative is nonvanishing and its winding number is zero at depth. The conjugate boundary values of $\log z'$ give $\theta=\p_u\ds_{\rm per}^{-1}\log q$. The kernel of $\ds_{\rm per}^{-1}$ and the oddness of $F'/F$ yield the Nekrasov equation \cite{bdt}
\begin{equation}\label{e:nek}
 \theta(u)=\frac1{3\pi}\int_0^\pi
 \log\left|\frac{\sin((u+t)/2)}{\sin((u-t)/2)}\right|
 \frac{\sin\theta(t)}{F(t)}\dD t .
\end{equation}
Positivity of the kernel on $(0,\pi)^2$ gives $B>0$ on $(0,\pi)$.

\begin{lemma}\label{l:wave}
We have $C^{-1}d\le F\le Cd$. The speed $c$ is bounded above and away from zero for small $\delta$, and $\delta\to0$ if and only if $q_0\to0$. Uniformly in that limit,
\begin{align}
 C^{-1}d^{2/3}\le b&\le Cd^{2/3},& |\p_u^j b|&\lesssim_j d^{2/3-j}, \label{e:b}\\
 C^{-1}d^{-1}\le V&\le Cd^{-1},& |\p_u^j V|&\lesssim_j d^{-1-j},\qquad j\ge1. \label{e:V}
\end{align}
For a fixed $r_*>0$ and $0<u<r_*$,
\begin{equation}\label{e:B}
 C^{-1}u(\delta+u)^{-2/3}\le B(u)\le Cu(\delta+u)^{-2/3}.
\end{equation}
\end{lemma}
\begin{proof}
On $[R/2,R]^2$ for small $R$ the logarithm in \eqref{e:nek} is bounded below by a positive constant. Integrate in $u$, use $\sin\theta\ge2\theta/\pi$ and cancel the positive integral of $\theta$ over this interval to obtain $F(R)\gtrsim R$. Monotonicity extends this to $\pi$. Since $\delta\le F\le\delta+|u|$, the first comparison follows. The lower bound on $c$ holds for all $\delta$ by \eqref{e:F} and integrability of $\log|u|$. The upper bound $c^2\le3(\delta+\pi)$ proves the assertions about the limits.

Choose $A$ so large that $F(AR)-F(R)\gtrsim R$ for $\delta\le R\le r_*$, with $Ar_*$ small. On $R\le t\le AR$, $0<u\le R$, the logarithm is at least $c_A u/R$. With $R=\max(u,\delta)$ this gives $\theta(u)\gtrsim\min(1,u/\delta)$. For $u<\delta$ the kernel is bounded above by $\log((u+t)/|u-t|)$, whose integral on $[0,2u]$ is $O(u)$ and whose value for $t>2u$ is $O(u/t)$. We first find $\theta(u)\lesssim (u/\delta)(1+\log(\delta/u))\lesssim (u/\delta)^{1/2}$. Reinserting this last bound for $2u<t<\delta$ yields $\theta(u)\lesssim u/\delta$ and proves \eqref{e:B}.

For uniform differentiation fix $u_*$ and put $d_*=d(u_*)$. The convolution density $f=F'/F$ is odd with $|f(t)|\lesssim 1/d(t)$. Localize its logarithmic potential with a smooth cutoff equal to one for $\dist(t,u_*)\le d_*/8$ and zero for $\dist(t,u_*)\ge d_*/4$, using circle distance. On this interval $|f|\lesssim d_*^{-1}$. Up to an additive constant the singular part of the kernel is $-\log(|u-t|/d_*)$, using the local representative of $u-t$. For $0<|h|\le d_*/16$ the integral of the absolute change of this logarithm under translation by $h$ is $O(|h|(1+\log(d_*/|h|)))$. This follows by separating $|t-u|\le 2|h|$ from its complement.

For $\dist(u,u_*)\le d_*/16$ and $j\ge1$ the $j$th derivative in $u$ of the far term is $O_j(d_*^{-j})$. On $|t|\le d_*/32$ pair $t$ with $-t$. The difference of the two differentiated kernels including the far cutoff is bounded by $C_j|t|d_*^{-j-1}$ by the mean value theorem. On the rest of $|t|\le 3d_*$ use $|f|\lesssim d_*^{-1}$ and separation from the evaluation point. On $|t|>3d_*$ integrate $O_j(|t|^{-1-j})$. This avoids a logarithmic loss.

It follows that the oscillation of $\theta$ between points a distance $|h|$ apart in the smaller interval is at most $C(|h|/d_*)^{1/2}$. Since $F'=\sin\theta$ and $C^{-1}d_*\le F\le Cd_*$ there, the same estimate holds for $d_*F'/F$. Differentiation of the localized potential gives a Hilbert transform of a H\"older continuous function and a smooth term. We apply Privalov's theorem for the periodic Hilbert transform \cite{cv} on the scale $d_*$. Iterating on successively smaller intervals of length comparable with $d_*$ gives $|\theta^{(j)}|\lesssim_j d^{-j}$. This proves \eqref{e:b}. Moreover $bq'=\sin\theta$ and $B=q\sin\theta$, whence
\[
 1-bB'=\cos^2\theta-bq\cos\theta\,\theta',\qquad
 V=\frac{\cos\theta}{3F}-\theta' .
\]
These identities give the upper bounds in \eqref{e:V}. They also identify the potential $-V$ in \eqref{e:translation} with the potential in Plotnikov's transformation of the steady linearization \cite{bdt}.

To obtain a lower bound in the presence of possible cancellation, we return to the pressure. Since the pressure is constant on the surface, the Cauchy--Riemann equations give
\[
 -\p_v P_{\rm fl}=(1-bB')\,\frac{X'^2+Y'^2}{X'}=q^2 V .
\]
Write $Z=(U-c)-\ii B$ for the boundary value of the relative complex velocity. On the boundary $\p_v Z=\ds_{\rm per}Z$ and the vertical coordinate has $v$-derivative $X'=1-\half\ds_{\rm per}|Z|^2$. Differentiating Bernoulli's law in the fluid and using the integral kernel of $\ds_{\rm per}$ gives
\begin{align}
 q^2 V=-\p_v P_{\rm fl}
 &=1+\Res(\overline Z\ds_{\rm per}Z)-\half\ds_{\rm per}|Z|^2 \notag\\
 &=1+\frac1{8\pi}\int_{-\pi}^\pi
 \frac{|Z(u)-Z(t)|^2}{\sin^2((u-t)/2)}\dD t .\label{e:pressure}
\end{align}
This is the period-$2\pi$ version of the Taylor sign identity in Kinsey and Wu \cite{kw}. Here we need a lower bound that increases as the crest sharpens. For small $d$, choose fixed large $A$ and take $t\in[Ad,2Ad]$ so that $q(t)\ge2q(u)$. The integral is bounded below by a constant times $d^{-1/3}$. Elsewhere the constant one suffices. Division by $q^2$, which lies between positive constant multiples of $d^{2/3}$, finishes the proof.
\end{proof}

After division by $c^2$, \eqref{e:babenko} is the steady wave equation studied by Buffoni, Dancer and Toland \cite{bdt}, with parameter and profile $(c^{-2},Y)$. Their Nekrasov parameter is $3c/q_0^3=1/\delta$, and the smooth nonstagnant monotone graphs considered here satisfy the conditions of their global existence result. We use the waves on this continuum with $\delta$ tending to zero. The inclination bound $|\theta|<\pi/5$ established in \cite{bdt} suffices; Amick \cite{amick} obtained a sharper bound. For any sequence of these waves with $\delta\to0$, compactness of the angles away from the crest \cite{bdt} and Kobayashi's computer-assisted uniqueness theorem for the extreme wave \cite{kob} identify the limiting profile. The estimate for $F$ permits dominated convergence of $\log F$. Thus $c$ converges and
\[
 s=\frac{(3cF(\pi))^{2/3}-q_0^2}{4\pi}\ \longrightarrow\ s_{\rm lim}.
\]
Use $F_*,\theta_*,c_*$ for the extreme profile and speed. The profile satisfies \eqref{e:F} with $\delta=0$ and \eqref{e:nek} on the open face. These identities follow by domination, using $C^{-1}(\delta+u)\le F\le C(\delta+u)$ and the vanishing of the log kernel at $t=0$ for each $u>0$. By Amick, Fraenkel and Toland \cite{aft}, $\theta_*(0+)=\pi/6$. Plotnikov and Toland \cite{pt} constructed an extreme wave convex between consecutive crests. By uniqueness \cite{kob} this is the limiting wave, so $\theta_*'\le0$ on $(0,\pi)$. 

\subsection{The upper bound}
The effect of the coupling in \eqref{e:spec} is seen most simply by using $V$ as the weight for the first component. For an eigenvector let $E=\int V|r|^2+|w|_{\ds}^2$. The coupling terms in \eqref{e:spec} cancel in
\[
 2\Res\lambda\,E=-\int (bV)'|r|^2+2\Res\ip{\ds w}{b w'}.
\]
For the harmonic extension $W$ of $w$ to $v<0$, Green's identity with $bW_u$ and integration in $u$ give
\[
 2\Res\ip{\ds w}{b w'}=\int_{-\infty}^0\int_{-\pi}^{\pi}
 b'(|W_u|^2-|W_v|^2)\dD u\dD v .
\]
The phases cancel on opposite faces. The right side is bounded in modulus by $\norm{b'}_\infty |w|_{\ds}^2$. Since $E>0$ for $\lambda\ne0$, \namedref{Lemma}{l:wave} proves
\begin{equation}\label{e:upper}
 |\Res\lambda|\le\tfrac12\max\big\{\norm{(bV)'/V}_\infty,\norm{b'}_\infty\big\}
 \lesssim\delta^{-1/3}.
\end{equation}

Since $\delta^{-1/3}=(3c)^{1/3}/q_0$ by \eqref{e:delta}, this is the upper bound suggested by the transport time at the crest. To obtain the equivalent in \eqref{e:equiv} we must still determine how the height approaches its limit and show that the spectral bound grows at this rate with a definite coefficient.

\section{The steepness and the shape of the crest}\label{sec:height}

By Bernoulli's law the relative speeds at the crest and at the trough determine the steepness through
\[
                  4\pi s=q(\pi)^2-q_0^2 .
\]
At the extreme wave the second term vanishes. In order to express a growth rate of order $q_0^{-1}$ in terms of $s_{\rm lim}-s$, we have to show that the change in $q(\pi)^2$ is of smaller order than $q_0^2$. A further question is whether the steepness orders the waves near the extreme end of the family. For this purpose a comparison with the extreme wave alone would leave an error which could exceed the difference in steepness of two nearby waves.

We shall compare two waves directly. Since $F=q^3/(3c)$ and $F(0)=\delta$, the relative change in $F$ can be large near the crest even when the two crest parameters are small. The weight in the following estimate allows for this behavior. At the trough it stays bounded away from zero.

\begin{proposition}[Comparison of two waves]\label{p:comparison}
Let $0<\beta<1$ and let $F_1,F_2$ be two profiles as in \eqref{e:F}, with $0\le\delta_2\le\delta_1$. We allow $F_2=F_*$ if $\delta_2=0$. For $\delta_1>0$ sufficiently small,
\begin{equation}\label{e:compare}
 \sup_{0<u\le\pi}(u+\delta_2)^\beta
 \left|\log \frac{F_1(u)}{F_2(u)}\right|
 \le C_\beta \delta_1^{\beta-1}(\delta_1-\delta_2).
\end{equation}
In particular, $F$ and the inclination $\theta$ are unique for every sufficiently small positive value of $\delta$ attained in this class.
\end{proposition}

Estimate \eqref{e:compare} also controls the rescaled profile near the crest. By taking $F_2=F_*$ and $u=\delta_1 x$, we obtain the behavior as $x\to\infty$ of every subsequential limit of the rescaled profiles. This matching condition is used to establish uniqueness of the limiting crest profile, which is needed for the spectral analysis in \cref{sec:limit}.

To see how the two issues are related, recall that $F'=\sin\theta$ and $3\theta=\HH\log F$, where $\HH=\p_u\ds_{\rm per}^{-1}$. Thus the difference of the inclinations is linear in $\log(F_1/F_2)$. If \eqref{e:compare} fails, a normalized difference must remain nonzero somewhere along the face of the wave. The limiting equation depends on whether this occurs away from the crest, at distances comparable to $\delta_1$, or at distances which tend to zero more slowly than $\delta_1$. We first establish the uniqueness results needed in these three cases.

\subsection{The singular integral near the corner}
The limiting corner has $F_*(u)\sim u/2$ and $\theta_*(u)\to\pi/6$ as $u\downarrow0$. The linear equation for a relative change $h$ in $F$ then involves $u h'$ and a singular integral invariant under dilations. Amick, Fraenkel and Toland \cite{aft} use $\tan(u/2)$ to pass from the half-period to the half-line. Taking its logarithm,
$t=\log\tan(u/2)$, turns the singular integral on the entire face into a convolution.

Our $\HH$ has symbol $\ii\sgn k$, equal to zero at $k=0$, and hence the opposite sign to the periodic Hilbert transform in \cite{cv}. Pairing the two halves of its periodic kernel for even $h$, we obtain
\begin{equation}\label{e:logHilbert}
 \begin{aligned}
 (\HH h)(u)&=\frac{\sin u}{\pi}\pv\int_0^\pi\frac{h(v)}{\cos u-\cos v}\dD v
            =(\mathcal K h)(t),\\
 (\mathcal K h)(t)&=\frac1\pi\pv\int_{\R}\frac{h(s)}{\sinh(s-t)}\dD s .
 \end{aligned}
\end{equation}
Here and below the argument specifies the coordinate in which the function is written. The formula follows from $\sin u=\operatorname{sech}t$, $\cos u=-\tanh t$ and $\dD u=\sin u\,\dD t$. The two exclusions defining the principal values agree in the limit since the ratio of the excluded lengths on either side tends to one.

For $|\Res z|<1$, pairing the two half-lines and logarithmically differentiating the cosine product \cite{nist} gives
\[
 \frac1\pi\pv\int_{\R}\frac{\mathrm{e}^{zs}}{\sinh s}\dD s
 =\frac{4z}{\pi}\sum_{j=0}^{\infty}\frac{1}{(2j+1)^2-z^2}
 =\tan(\pi z/2).
\]
In particular $\mathcal K$ is bounded and skew-adjoint on $L^2(\R)$. We write $L_b^2$ and $H_b^1$ for the spaces in which multiplication by $\mathrm{e}^{bt}$ puts the function in $L^2(\R)$ and $H^1(\R)$, respectively. The Fourier multiplier of $\mathrm{e}^{bt}\mathcal K \mathrm{e}^{-bt}$ is $\tan(\pi(-b+\ii\xi)/2)$ for $|b|<1$.

\begin{lemma}\label{l:strip}
Let $0<\gamma<1$. For $-1/2\le b\le\gamma$ the operator
\[
             \mathcal T=\p_t+1-\mathcal K/\sqrt3
\]
has a bounded inverse from $L_b^2$ to $H_b^1$, uniformly in $b$. These inverses agree on intersections of the input spaces. If $\mathcal T h=0$ in distributions and $\mathrm{e}^{bt}h$ is bounded on the whole line for one such $b$, then $h=0$.
\end{lemma}
\begin{proof}
The symbol of the conjugated operator is $m(-b+\ii\xi)$, where
\[
 m(z)=1+z-\frac1{\sqrt3}\tan(\pi z/2),\qquad
 \Res\tan(\pi z/2)=\frac{\sin(\pi\Res z)}{\cos(\pi\Res z)+\cosh(\pi\Imm z)} .
\]
For $-\gamma\le\Res z\le0$ the last quotient is nonpositive. For $0\le\Res z\le1/2$ it is at most one. Hence $\Res m\ge\min(1-\gamma,1-1/\sqrt3)>0$ throughout the strip. Since the tangent is bounded there, $|m(z)|\gtrsim_\gamma 1+|\Imm z|$, and Plancherel's theorem gives the inverse bound.

For smooth compactly supported data the bilateral Laplace transform decreases faster than any power on vertical lines, uniformly in the strip. We may therefore move the inversion contour from one line $\Res z=-b$ to another. Truncation and smoothing in both norms prove agreement on intersections. Finally, if $\mathrm{e}^{bt}h$ is bounded, it defines a tempered distribution. The conjugated kernel has exponentially decaying tails and a principal value singularity at zero, so by duality it acts on tempered distributions by the same smooth Fourier multiplier. Dividing by $m(-b+\ii\xi)$ now gives $h=0$.
\end{proof}

\subsection{The linearized equation at the extreme wave}
In this subsection $F=F_*$ and $\theta=\theta_*$. A relative variation $h$ of $F$ gives the variations $Fh$ of the primitive and $\HH h/3$ of the inclination. We need uniqueness even for solutions of the resulting equation which are initially allowed to grow at the crest.

\begin{lemma}\label{l:outer}
Let $h$ be even and periodic, locally $H^1$ off the crest, with $|h(u)|\lesssim |u|^{-\beta}$, $0<\beta<1$. If
\begin{equation}\label{e:outer}
 (Fh)'=\tfrac13\cos\theta\,\HH h,\qquad 0<u<\pi ,
\end{equation}
then $h=0$.
\end{lemma}
\begin{proof}
We shall multiply \eqref{e:outer} by $h'/\cos\theta$ and use convexity of the extreme wave. To justify this calculation we first prove that $h$ vanishes at the crest. In the coordinate of \eqref{e:logHilbert} the equation takes the form
\[
 h_t+\frac{\sin u\sin\theta}{F}h
     =\frac{\sin u\cos\theta}{3F}\mathcal K h .
\]
The two coefficients tend to $1$ and $1/\sqrt3$, respectively, as $t\to-\infty$.

Fix $\beta<\gamma<1$. For $t\le T$ denote the two coefficients by $B(t)$ and $A(t)$, respectively, and extend them by their limiting values for $t>T$. Let $\chi$ be smooth, equal to one for $t\le T-1$ and zero for $t\ge T$. We have
\[
 \mathcal T(\chi h)=(1-B)\chi h+(A-1/\sqrt3)\mathcal K(\chi h)
                    +\chi' h+A[\chi,\mathcal K]h .
\]
In the commutator, $\chi(t)-\chi(s)$ cancels the singularity on the diagonal. At $-\infty$ the commutator is $O_T(\mathrm{e}^t)$ because $h$ is bounded on $[T-1,\infty)$. At $+\infty$ it is $O_T(\mathrm{e}^{-t})$ since $|h(s)|\lesssim \mathrm{e}^{-\beta s}$ as $s\to-\infty$. Thus the last two terms belong to $L_\gamma^2\cap L_{-1/2}^2$.

Initially $\chi h\in L_\gamma^2$, and the equation gives $\chi h\in H_\gamma^1$. By taking $T$ sufficiently negative we make the operator given by the first two terms followed by $\mathcal T^{-1}$ a contraction on both weighted $L^2$ spaces. By \namedref{Lemma}{l:strip} the Neumann series in these spaces agree term by term. Their limits agree locally, and the equation now gives $\chi h\in H_{-1/2}^1$. Returning to $u$, we obtain
\[
 h(u)=O(u^{1/2}),\qquad \int_0^\pi u|h'|^2\dD u<\infty,\qquad
 h'\in L^1(0,\pi).
\]
The last assertion follows by Cauchy--Schwarz applied to $\mathrm{e}^{-t/2}h_t$ near $-\infty$. In particular the even extension of $h$ has no jump at zero.

It suffices to consider real $h$. On odd functions the kernel of $\ds_{\rm per}^{-1}$ on the half-period is
\[
 G(u,v)=\frac1\pi\log\left|\frac{\sin((u+v)/2)}{\sin((u-v)/2)}\right|>0 .
\]
The positive weight $p=F'/F$ satisfies $Gp=3\theta$ by \eqref{e:nek}. We use the argument of Schur's test \cite{dz}, inserting the weight $p$ to account for the corner. The elementary inequality
\[
 2|h'(u)h'(v)|\le |h'(u)|^2\,p(v)/p(u)+|h'(v)|^2\,p(u)/p(v)
\]
and symmetry of $G$ give
\begin{equation}\label{e:schur}
 \frac13\int_0^\pi h'\HH h\dD u
 \le\frac13\iint_{(0,\pi)^2} G(u,v)|h'(u)h'(v)|\dD u\dD v
 \le\int_0^\pi \frac{\theta F}{\sin\theta}|h'|^2\dD u .
\end{equation}
Indeed $\HH h=\ds_{\rm per}^{-1}h'$ by Fourier coefficients, and the last integral is finite since $F(u)\sim u/2$ at the crest and $\theta/\sin\theta\to1$ at the trough. Tonelli's theorem therefore justifies the pairing in spite of the singularity of $p$.

Multiplying \eqref{e:outer} by $h'/\cos\theta$ and integrating by parts, we find from \eqref{e:schur} that
\[
 0\ \ge\
 \int_0^\pi F\left(\frac1{\cos\theta}-\frac{\theta}{\sin\theta}\right)|h'|^2\dD u
 -\frac12\int_0^\pi(\tan\theta)'h^2\dD u\ \ge\ 0 .
\]
Here $\tan\theta\,h^2$ vanishes at both endpoints, and convexity of the extreme wave between consecutive crests gives $\theta'\le0$ \cite{pt,kob}. Since $\tan\theta>\theta$ on $(0,\pi)$, the coefficient of $|h'|^2$ is strictly positive there. Thus $h$ is constant, and $h(0)=0$ completes the proof.
\end{proof}

\subsection{The two limiting profiles near the crest}
The comparison at points tending to the crest requires a distinction between the scale on which the crest is smooth and the larger scales on which its corner is already visible. Both limits follow from the same rescaling of \eqref{e:nek}.

Let $\delta_n\to0$ and $r_n\to0$ with $r_n>0$ and $\delta_n/r_n\to d_0\in[0,\infty)$. By \namedref{Lemma}{l:wave} and its proof, the pair
\[
 \left(\frac{F_n(r_nx)}{r_n},\,\theta_n(r_nx)\right)
\]
is precompact in $C^\infty$ on compact subsets of $x>0$, also through $x=0$ if $d_0>0$. For $x>0$ each limiting pair $P,\Theta$ satisfies
\begin{align}
 P(x)&=d_0+\int_0^x\sin\Theta(y)\dD y,\notag\\
C^{-1}(d_0+x)&\le P(x)\le C(d_0+x),\notag\\
 \Theta(x)&=\frac1{3\pi}\int_0^\infty
 \log\left|\frac{x+y}{x-y}\right|\frac{\sin\Theta(y)}{P(y)}\dD y,
 \qquad 0<\Theta(x)\le\pi/5,\label{e:inner}\\
 \Theta'(x)&\le\frac{\cos\Theta(x)}{3P(x)}.\label{e:pressureinner}
\end{align}
When $d_0>0$ the values at the endpoint are $P(0)=d_0$ and $\Theta(0)=0$. To verify the integral equation, observe that the logarithm in the rescaled periodic equation is bounded above by $\log|(x+y)/(x-y)|$ since $\sin s/s$ decreases on $(0,\pi)$. For fixed $x>0$ the product of this bound with $C/y$ is integrable at zero, at $y=x$ and at infinity. Thus \eqref{e:inner} follows by dominated convergence. The angle bounds follow from the lower estimate near the crest in the proof of \namedref{Lemma}{l:wave} and from \cite{bdt}. Finally, \eqref{e:pressureinner} follows from $V=\cos\theta/(3F)-\theta'>0$.

If $d_0=0$, the lower bound for the inclination is independent of $x>0$ in the limit. The uniqueness theorem of Amick, Fraenkel and Toland \cite{aft} then yields
\begin{equation}\label{e:intermediate}
 \Theta(x)=\pi/6,\qquad P(x)=x/2 .
\end{equation}
This also holds for rescalings of the extreme wave itself.

If $d_0>0$, the same corner describes the behavior at infinity. To see this, let $R\to\infty$ and consider $P(Rx)/R,\Theta(Rx)$. The derivative and angle estimates inherited from the periodic waves give compactness on every compact subinterval of $(0,\infty)$. The preceding domination applies again and the initial value tends to zero. By \eqref{e:intermediate} every limit is the same. In particular $P(x)/x\to1/2$ as $x\to\infty$.

We next compare two such profiles. We need uniqueness for an arbitrary solution of the homogeneous equation, since a normalized difference may have a nonzero limit even when the two profiles themselves have the same limit. The pressure inequality \eqref{e:pressureinner} gives the sign needed for this argument.

\begin{lemma}\label{l:inner}
For every limiting profile with $d_0>0$,
\begin{equation}\label{e:minP}
 P(x)\ge m_0 x,\qquad m_0=\sin(\pi/12).
\end{equation}
For two such limits $P_i,\Theta_i$ define
\begin{equation}\label{e:means}
 L=\int_0^1 P_1^{1-a}P_2^a\dD a,\quad
 A=\int_0^1\cos((1-a)\Theta_1+a\Theta_2)\dD a .
\end{equation}
Let $h$ be real and locally $H^1$ on $[0,\infty)$, with $h(0)=0$ and $h(x)=O(x^{-\beta})$ at infinity for some $\beta>0$. If
\begin{equation}\label{e:innerdiff}
 (Lh)'(x)=\frac{A(x)}3\,\frac{2x}{\pi}\pv\int_0^\infty\frac{h(y)}{y^2-x^2}\dD y,
\end{equation}
then $h=0$.
\end{lemma}
\begin{proof}
Since $P(x)/x$ tends to infinity at zero and to $1/2$ at infinity, its infimum, if less than $1/2$, is attained at some $x_0>0$. At that point $P(x_0)/x_0=P'(x_0)=\sin\Theta(x_0)$. In \eqref{e:inner} retain the part $y>x_0$ and write
\[
 \frac{P'(y)}{P(y)}=\frac1y+\frac{\dD}{\dD y}\log\frac{x_0P(y)}{yP(x_0)} .
\]
The logarithm on the right is nonnegative, vanishes to at least second order at $x_0$ and is bounded at infinity. As the kernel decreases for $y>x_0$, the second term contributes a nonnegative integral by integration by parts. It follows that
\[
 3\pi\Theta(x_0)\ge\int_{x_0}^\infty
        \log\frac{y+x_0}{y-x_0}\,\frac{\dD y}{y}
 =2\sum_{j\ge0}(2j+1)^{-2}=\pi^2/4 .
\]
This gives \eqref{e:minP}.

To prove uniqueness we use the skew-adjointness of the singular integral in \eqref{e:innerdiff} with respect to $\dD x/x$. Indeed, in the coordinate $\log x$ the integral with prefactor $2x/\pi$ is precisely $\mathcal K$ in \eqref{e:logHilbert}. We can perform the integration by parts in $x$ itself. For $\Theta_a=(1-a)\Theta_1+a\Theta_2$, \eqref{e:pressureinner}, \eqref{e:minP} and concavity of the cosine give
\[
 x\Theta_a'\le\frac{(1-a)\cos\Theta_1+a\cos\Theta_2}{3m_0}
              \le\frac{\cos\Theta_a}{3m_0}.
\]
Thus $x A'\ge-\sin(\pi/5)A/(3m_0)$ and, since $L'\ge0$,
\[
 x\frac{\dD}{\dD x}\log(xAL)\ge1-\frac{\sin(\pi/5)}{3\sin(\pi/12)}>0 .
\]
Multiplying \eqref{e:innerdiff} by $h/(xA)$ and integrating, we obtain
\begin{equation}\label{e:innerenergy}
 \begin{aligned}
 &\left[\frac{Lh^2}{2xA}\right]_{\eps}^{R}
  +\frac12\int_{\eps}^{R}\frac{Lh^2}{xA}
           \frac{\dD}{\dD x}\log(xAL)\dD x\\
 &\hspace{16mm}=\frac13\int_{\eps}^{R} h(x)
   \left(\frac{2x}{\pi}\pv\int_0^\infty\frac{h(y)}{y^2-x^2}\dD y\right)
        \frac{\dD x}{x} .
 \end{aligned}
\end{equation}
At zero $h(x)^2\le x\int_0^x|h'|^2=o(x)$, and at infinity $L/x$ is bounded while $h(x)=O(x^{-\beta})$. Consequently $h\in L^2(\dD x/x)$ and the boundary terms vanish as $\eps\downarrow0$, $R\to\infty$. The right-hand side tends to zero by skew-adjointness. The strict positivity just established forces $h=0$.
\end{proof}

\subsection{Proof of the comparison estimate}
\begin{proof}[Proof of \namedref{Proposition}{p:comparison}]
For two periodic profiles take $h=\log(F_1/F_2)$ and form the means $L,A$ in \eqref{e:means} with $F_i,\theta_i$ in place of $P_i,\Theta_i$. Then $Lh=F_1-F_2$ and $\sin\theta_1-\sin\theta_2=A(\theta_1-\theta_2)$. Hence
\begin{equation}\label{e:pair}
                       (Lh)'=\tfrac13 A\,\HH h .
\end{equation}
This identity is exact even when the parameters are arbitrarily close.

Suppose \eqref{e:compare} fails for a sequence of pairs with $\delta_{1,n}\to0$. Write $h_n$ for the logarithmic difference on the $n$th pair. We can arrange that
\[
 N_n=\sup_{0<u\le\pi}(u+\delta_{2,n})^\beta |h_n(u)|>0,\qquad
 \frac{\delta_{1,n}^{\beta-1}(\delta_{1,n}-\delta_{2,n})}{N_n}\longrightarrow0 .
\]
This includes the case of distinct profiles at the same parameter. Choose $u_n>0$ at which the weighted difference is at least $N_n/2$.

First suppose that $u_n\to u_0>0$ along a subsequence. The functions $h_n/N_n$ are bounded by $|u|^{-\beta}$ in the cell. Their Hilbert transforms are bounded in $L^2$ locally away from zero. Indeed, on a neighborhood of any closed subinterval away from zero we apply the $L^2$ estimate to the localized input. The remaining integral is bounded by kernel separation and the integrability of $|u|^{-\beta}$. As $L_n,A_n$ converge smoothly there to $F_*,\cos\theta_*$ and $F_*$ is locally bounded away from zero, \eqref{e:pair} gives local $H^1$ bounds, including through $\pi$ by periodicity. Passing to a subsequence we obtain local uniform convergence. The localized transforms converge in $L^2$ and the remaining integrals converge by domination. The limit therefore solves \eqref{e:outer} and is nonzero at $u_0$, in contradiction to \namedref{Lemma}{l:outer}.

It remains to consider $u_n\to0$. Here we rescale by the larger of the distance to the crest and the crest parameter. Put
\[
 r_n=\max(u_n,\delta_{1,n}),\qquad
 f_n(x)=\frac{r_n^\beta}{N_n}h_n(r_n x),\quad |x|\le\pi/r_n .
\]
Then $|f_n(x)|\le |x|^{-\beta}$ and $|f_n(u_n/r_n)|\ge 2^{-1-\beta}$. In these variables the kernel of $\HH$ on the whole cell is
\[
 -\frac{r_n}{2\pi}\cot\frac{r_n(x-y)}2 .
\]
On bounded intervals it differs from $1/(\pi(y-x))$ by a smooth kernel tending uniformly to zero. For $x$ bounded and $|y|$ large in the rescaled cell its modulus is at most $C/|y|$. Thus the tails converge uniformly to zero as the cutoff radius tends to infinity. The possible singularity $|y|^{-\beta}$ at zero is integrable away from the observation point. The same localization argument as above, applied to \eqref{e:pair} with coefficients $L_n(r_n x)/r_n$ and $A_n(r_n x)$, gives local $H^1$ bounds and subsequential local uniform convergence on $x>0$. By evenness, the limiting integral is precisely the one in \eqref{e:innerdiff}.

If $u_n/\delta_{1,n}\to\infty$, then $r_n=u_n$ eventually. Both rescaled waves have the corner limit \eqref{e:intermediate}. Hence $L_n(r_nx)/r_n\to x/2$ and $A_n(r_nx)\to\sqrt3/2$ locally smoothly on $x>0$. The limit $f$ satisfies
\[
 (xf)'=\frac{1}{\sqrt3}\frac{2x}{\pi}\pv\int_0^\infty
        \frac{f(y)}{y^2-x^2}\dD y,\qquad |f(x)|\le x^{-\beta},\qquad f(1)\ne0 .
\]
In the coordinate $t=\log x$ we have $\mathcal T[f(\mathrm{e}^{\,\cdot})]=0$ with $\mathrm{e}^{\beta t}f(\mathrm{e}^t)$ bounded on the line. This contradicts \namedref{Lemma}{l:strip} with $b=\beta$.

Finally suppose $u_n/\delta_{1,n}$ stays bounded, so that $C^{-1}\delta_{1,n}\le r_n\le C\delta_{1,n}$. If $\delta_{2,n}\le\delta_{1,n}/2$ along a subsequence, the bounds $C^{-1}(\delta_i+u)\le F_i\le C(\delta_i+u)$ imply
\[
 |h_n(u)|\le C+\log\left(1+\frac{\delta_{1,n}}{u+\delta_{2,n}}\right).
\]
The weighted difference at $u_n$ is then $O(\delta_{1,n}^\beta)$, contrary to the choice of $N_n$. Thus we may assume $\delta_{2,n}>\delta_{1,n}/2$. Both $\delta_{i,n}/r_n$ now have positive subsequential limits. Moreover,
\[
 |f_n(x)|\lesssim(1+|x|)^{-\beta},\qquad
 |f_n(0)|=\frac{r_n^\beta}{N_n}\log\frac{\delta_{1,n}}{\delta_{2,n}}
 \lesssim \frac{\delta_{1,n}^{\beta-1}(\delta_{1,n}-\delta_{2,n})}{N_n}\to0 .
\]
The compactness argument therefore applies through zero. The limiting coefficients are the means \eqref{e:means} of two profiles with positive initial values. The limit of $f_n$ solves \eqref{e:innerdiff}, vanishes at zero and is nonzero at a limit point of $u_n/r_n$. This contradicts \namedref{Lemma}{l:inner} and proves \eqref{e:compare}.
\end{proof}

\subsection{Steepness and uniqueness of the rescaled crest}
We now return to the two consequences of \eqref{e:compare} stated at the beginning of this section.

\begin{proposition}[Local parametrization by steepness]\label{p:height}
For sufficiently small positive $\delta$ the wave in the stated class is unique up to translation. As $\delta$ decreases to zero, $q_0$ decreases strictly and $s$ increases strictly to $s_{\rm lim}$. For every $0<\eps<1$,
\begin{equation}\label{e:steep}
 4\pi(s_{\rm lim}-s)=q_0^2+O_\eps(q_0^{3-\eps}).
\end{equation}
\end{proposition}
\begin{proof}
By \eqref{e:F} the mean of $\log F$ determines $c$, and $q(\pi)^2=(3cF(\pi))^{2/3}$. Since $u^{-\beta}$ is integrable and the trough values of $F$ stay bounded above and away from zero, integration and evaluation at the trough in \eqref{e:compare} give
\[
 |c_1-c_2|+|q_1(\pi)^2-q_2(\pi)^2|
 \le C_\beta\delta_1^{\beta-1}(\delta_1-\delta_2).
\]
Taking the second wave to be the extreme wave, we obtain $4\pi(s_{\rm lim}-s)=q_0^2+O_\beta(\delta^\beta)$. The choice $\beta=1-\eps/3$ gives \eqref{e:steep} since $C^{-1}q_0^3\le\delta\le Cq_0^3$.

For the ordering of two waves let $\delta_1>\delta_2$. At the crest,
\begin{align*}
 q_1(0)^2-q_2(0)^2
 &=(3c_1)^{2/3}(\delta_1^{2/3}-\delta_2^{2/3})
   +O_\beta\big(\delta_1^{\beta-1/3}(\delta_1-\delta_2)\big)\\
 &\gtrsim \delta_1^{-1/3}(\delta_1-\delta_2).
\end{align*}
The change at the trough is therefore of smaller order for $\beta>2/3$, and
\begin{equation}\label{e:secant}
 4\pi(s_2-s_1)
 =\big(q_1(0)^2-q_2(0)^2\big)\big[1+O_\beta(\delta_1^{\beta-2/3})\big].
\end{equation}
In particular, strict ordering holds no matter how close the two parameters are.

It remains to check that these parameters describe the waves near the extreme end. On the connected family of Buffoni, Dancer and Toland \cite{bdt} the Nekrasov parameter $1/\delta$ is continuous and unbounded. Hence $\delta$ takes every value in some interval $(0,\delta_0)$. For each such parameter, \namedref{Proposition}{p:comparison} determines $F$ uniquely, hence also $c$ by \eqref{e:F}. Bernoulli's law then determines $Y$ from $q$, and $X'=1+\ds_{\rm per}Y$ fixes $X$ up to translation. The bounds on $c$ and $q(\pi)^2$ above give continuity of $s$ in $\delta$. Thus all sufficiently close steepnesses from below occur. The parametrization is local to this end of the family.
\end{proof}

The leading term in \eqref{e:steep} agrees with the expansion of Longuet-Higgins and Fox \cite{fox}. The error term here does not resolve the oscillatory correction in that expansion. The significance of \eqref{e:secant} for our purposes is that the error is relative to the difference of the two squared crest speeds.

It remains to determine which profile enters the limiting spectral problem. The comparison with the extreme wave gives exactly the decay at infinity required in \namedref{Lemma}{l:inner}.

\begin{proposition}[Uniqueness of the rescaled crest]\label{p:unique}
As $\delta\to0$, the functions $F(\delta x)/\delta$ and $\theta(\delta x)$ converge in $C^\infty_{\rm loc}(\R)$ to a unique pair $P,\Theta$, with $P$ even and $\Theta$ odd. They satisfy \eqref{e:inner} for $x>0$ with $d_0=1$ and, for each $0<\beta<1$,
\begin{equation}\label{e:match}
 \left|\log\frac{2P(x)}{x}\right|\lesssim_\beta x^{-\beta}\qquad(x\ge1).
\end{equation}
\end{proposition}
\begin{proof}
For fixed $x>0$ and $\delta x\le\pi$, comparison with the extreme wave gives
\[
 \left|\log\frac{F(\delta x)/\delta}{F_*(\delta x)/\delta}\right|
 \le C_\beta x^{-\beta}.
\]
As $F_*(\delta x)/\delta\to x/2$, every subsequential limit satisfies \eqref{e:match}. For any two such limits $h=\log(P_1/P_2)$ therefore decays at infinity, and $h(0)=0$ since $P_1(0)=P_2(0)=1$. Subtracting the two angle equations in \eqref{e:inner} and integrating by parts yields
\begin{align*}
 \Theta_1(x)-\Theta_2(x)
 &=\frac1{3\pi}\int_0^\infty\log\left|\frac{x+y}{x-y}\right|h'(y)\dD y\\
 &=\frac{2x}{3\pi}\pv\int_0^\infty\frac{h(y)}{y^2-x^2}\dD y .
\end{align*}
The boundary terms vanish at both ends, and those at $x\pm\eps$ cancel up to $O_x(\eps|\log\eps|)$. As $Lh=P_1-P_2$ and $P_i'=\sin\Theta_i$, we recover \eqref{e:innerdiff}. By \namedref{Lemma}{l:inner}, $h=0$, so the two limits agree. Compactness now gives convergence of the whole family.
\end{proof}

\section{Counting real eigenvalues above a positive threshold}\label{sec:index}

By \eqref{e:upper}, the growth rate of any disturbance is bounded by a constant times $q_0^{-1}$. We shall show that disturbances of the same period as the wave already attain this order of growth.

\begin{proposition}\label{p:real}
There is a constant $a_0>0$ such that for all sufficiently small $q_0$ the periodic spectrum $\Sigma_0$ contains a real eigenvalue $L\ge a_0/q_0$.
\end{proposition}

How many real eigenvalues can exceed a prescribed $L>0$? In the periodic problem a reflection turns the two equations in \eqref{e:spec} into a symmetric system. We can therefore detect real eigenvalues by counting changes in the number of negative directions of its quadratic form. To obtain the growth rate in \namedref{Proposition}{p:real}, we need to carry out the count as $L$ itself tends to infinity. The length of the interval $\delta<|u|<L^{-3}$ on a logarithmic scale will determine our lower bound.

\subsection{Reflection and the count of negative directions}

Throughout this section the functions are real and periodic. We denote reflection about the crest by $\RR f(u)=f(-u)$. Setting $\lambda=L$ in \eqref{e:spec}, interchanging the two equations and reflecting them gives the operator
\begin{equation}\label{e:ref}
 T_L=\begin{pmatrix}\RR&0\\0&-\RR\end{pmatrix}
 \begin{pmatrix}-V&\p_u-Lm\\-\p_u+Lm&-\ds\end{pmatrix}.
\end{equation}
It is symmetric since $m,V$ are even, $\RR\p_u=-\p_u\RR$ and $\RR\ds=\ds\RR$. Its quadratic form on $\mathcal X=(H^{1/2}_{\rm per})^2$ is
\begin{equation}\label{e:form}
 Q_L(r,w)=-\int V(\RR r)r+2\ip{\RR r}{w'-Lm w}+\ip{\RR w}{\ds w}.
\end{equation}
A weak solution of $T_L(r,w)=0$ is smooth by the regularity argument of \cref{sec:wave}. Thus the nullity of the form is precisely the geometric multiplicity of $L$ in \eqref{e:spec}.

To see why a relative count is needed, recall that $\HH=\p_u\ds^{-1}$ exchanges even and odd functions and $\p_u\HH=-\ds$. Completing the square gives
\[
 Q_0(r,w)=\ip{\RR r}{(\ds-V)r}
    +\ip{\RR(w+\HH r)}{\ds(w+\HH r)} .
\]
In the coordinates $(r,w+\HH r)$, with the $H^{1/2}$ inner product induced by $1+\ds$, the operator representing $Q_L$ thus has the form $J_0+K_L$, where $J_0=\diag(\RR,\RR)$ and $K_L$ is compact. Indeed all the remaining terms have order zero and the embedding $H^{1/2}_{\rm per}\hookrightarrow L^2_{\rm per}$ is compact for each fixed wave.

Write $P_n$ for the projection onto frequencies $|k|\le n$. The preceding completion of the square preserves each $P_n\mathcal X$. On this space $J_0$ has exactly $2n$ negative directions, one for each sine mode in each component. Accordingly, for $L\notin\Sigma_0$ we consider
\begin{equation}\label{e:index}
 I_L=\lim_{n\to\infty}\{n_-(Q_L|_{P_n\mathcal X})-2n\},
\end{equation}
where $n_-$ denotes the maximal dimension of a subspace on which the form is negative definite. This is the finite-dimensional approximation of the relative Morse index for a compact perturbation of a symmetry. We follow the stabilization argument of Fitzpatrick, Pejsachowicz and Recht \cite{fpr}, subtracting the negative dimension of $J_0$ on our Fourier subspace.

\begin{lemma}\label{l:index}
For real $L\notin\Sigma_0$ the integers in \eqref{e:index} stabilize. Their limit is locally constant off the spectrum and equals one for all sufficiently large $L$.
\end{lemma}
\begin{proof}
Extend the compression by $J_0$ on the omitted modes. The resulting operators $J_0+P_nK_LP_n$ converge in norm to $J_0+K_L$, uniformly for $L$ in compact intervals. If the limit is invertible, two sufficiently fine approximations are joined by a line segment of invertible operators. Restricting this segment to the larger of the two finite sections, we see that each additional pair of frequencies contributes exactly two negative directions. This proves stabilization and, by continuity in $L$, local constancy.

For a fixed wave, deform $(m,V)$ linearly to $(1,0)$. At a positive real eigenvalue of any of these systems we have
\[
 Lm_{\min}\norm w_2\le\norm V_\infty\norm r_2,\qquad
 Lm_{\min}\norm r_2\le Lm_{\max}\norm w_2+\norm V_\infty\norm r_2 .
\]
Indeed, pairing the second equation of \eqref{e:spec} with $w$ gives the first estimate. Pairing the first equation with $r$ and using $\norm{\ds w}_2=\norm{w'}_2=\norm{Lm w+Vr}_2$ gives the second. Since $m$ stays bounded away from zero and $m,V$ remain bounded throughout the deformation, these estimates exclude positive eigenvalues above a fixed bound depending on the wave. The norm convergence above is uniform along this deformation, so the index at such $L$ is unchanged.

When $(m,V)=(1,0)$ the two off-diagonal blocks of \eqref{e:ref} are invertible on each finite section, and the upper left block vanishes. The lower right block can therefore be taken continuously to zero without changing the inertia. There are then $2n+1$ negative directions, giving $I_L=1$.
\end{proof}

To obtain a lower bound for $I_L$ uniform in the wave, we first retain all but a bounded number of the odd directions. We then add even functions supported near the crest.

\subsection{A uniform estimate for odd functions}

The translation mode $B$ in \eqref{e:translation} is odd and positive on $(0,\pi)$. It gives equality in $\int Vv^2\le |v|_{\ds}^2$ for $v=B$. The following estimate shows that a fixed number of orthogonality conditions suffices to obtain a strict inequality uniformly as the wave approaches stagnation.

\begin{lemma}\label{l:odd}
There are $\eta>0$ and an integer $n_0$ independent of the wave such that for every odd $v\in H^{1/2}_{\rm per}$ orthogonal to the first $n_0$ sine modes,
\begin{equation}\label{e:odd}
 \int Vv^2\le(1-\eta)|v|_{\ds}^2 .
\end{equation}
\end{lemma}
\begin{proof}
We use the quadratic ground state representation with the translation mode as the positive solution on the half-period. For the general nonlocal identity see Frank and Seiringer \cite{fs}. To obtain the kernel for odd functions, suppose first that $v$ is smooth and vanishes near $0$ and $\pi$. Subtracting $\ip{v^2/B}{(\ds-V)B}=0$ and pairing the two halves of the period, we obtain
\begin{align*}
 |v|_{\ds}^2-\int Vv^2
 &=\int_0^\pi\!\int_0^\pi J_o(u,t)B(u)B(t)
   \left|\frac{v(u)}{B(u)}-\frac{v(t)}{B(t)}\right|^2\dD t\dD u,\\
 J_o(u,t)&=\frac{\csc^2((u-t)/2)-\csc^2((u+t)/2)}{4\pi}>0 .
\end{align*}
For smooth odd $v$ the cutoff at the endpoints incurs an error tending to zero in $H^1$, since $v$ vanishes there. By density and Fatou's lemma the left side dominates the integral on the right for every odd $v\in H^{1/2}_{\rm per}$.

To estimate the integral, take $r_j=2^{-j}r_*$, $E_j=(r_j/2,r_j)$, $j\ge0$, with $r_*$ as in \eqref{e:B}. Denote by $d_j$ the mean of $v/B$ on $E_j$. For $u,t$ in $E_j\cup E_{j+1}$ we have $C^{-1}B(r_j)\le B(u),B(t)\le CB(r_j)$ and $J_o(u,t)\gtrsim r_j^{-2}$, since the numerator after reduction to a common denominator is $\sin u\sin t$. Restricting the integral to pairs of points in the same or adjacent intervals and applying Jensen's inequality gives
\[
 |v|_{\ds}^2-\int Vv^2\gtrsim\sum_{j\ge0}B(r_j)^2
 \left(\frac1{|E_j|}\int_{E_j}\left|\frac vB-d_j\right|^2
             +|d_{j+1}-d_j|^2\right).
\]
By \eqref{e:B}, $B(r_j)/B(r_i)\lesssim 2^{-(j-i)/3}$ for $j\ge i$. Multiplying
$d_j=d_0+\sum_{i<j}(d_{i+1}-d_i)$ by $B(r_j)$ and applying the $\ell^1*\ell^2$ inequality to this geometric bound, we obtain
\[
 \sum_{j\ge0} B(r_j)^2d_j^2
 \lesssim \norm v_2^2+\sum_{j\ge0}B(r_j)^2|d_{j+1}-d_j|^2 ,
\]
where we used $B(r_0)^2d_0^2\lesssim\norm v_2^2$. Hence, on summing over $E_j$,
\[
 \int_0^{r_*}\frac{|v(u)|^2}{u}\dD u
 \lesssim |v|_{\ds}^2-\int Vv^2+\norm v_2^2 .
\]
Since $V\lesssim 1/u$ on $(0,r_*)$ and $V$ is uniformly bounded outside a neighborhood of the crest, this estimate gives
$|v|_{\ds}^2\lesssim |v|_{\ds}^2-\int Vv^2+\norm v_2^2$.
The last term is at most $(n_0+1)^{-1}|v|_{\ds}^2$ on the stated subspace. Taking $n_0$ sufficiently large proves \eqref{e:odd}.
\end{proof}

To use this estimate for $L>0$, we shall need a weighted bound for the Hilbert transform. The general weighted theorem for conjugate functions is due to Hunt, Muckenhoupt and Wheeden \cite{hmw}. By \eqref{e:b}, $b$ and $m$ are comparable to $d^{2/3}$ and $d^{-2/3}$, respectively. In this case a direct proof gives uniformity in $q_0$.

\begin{lemma}\label{l:hilbert}
The Hilbert multiplier $\HH$ and the projection onto constants are bounded on $L^2(b\dD u)$ and on $L^2(m\dD u)$ uniformly in the wave.
\end{lemma}
\begin{proof}
Partition $0<|u|\le\pi$ into dyadic annuli. For the same or adjacent annuli use the unweighted estimate and the comparability of each weight there. On separated annuli of radii $r<R$ the absolute kernel is $O(1/R)$. By \eqref{e:b} the ratio of the weights in either direction is at most $C(R/r)^{2/3}$. Thus the operator norm between the two weighted pieces is bounded by
$C(r/R)^{1/2}(R/r)^{1/3}$. Summation of the geometric series gives the claim for $\HH$. The assertion for the constant projection follows from $\av b\av m\lesssim1$.
\end{proof}

\subsection{The contribution of transport}

We shall prove that for some fixed $a_2,C,L_0,c_0>0$,
\begin{equation}\label{e:index2}
 I_L\ge a_2\log\frac1{\delta L^3}-C
 \qquad (L\ge L_0,\quad\delta L^3\le c_0,\quad L\notin\Sigma_0).
\end{equation}
Consider the odd part $h$ of $r$ in \eqref{e:form}. Writing $w_o$ for the odd part of $w$, we find the term $2L\ip{mh}{w_o}$. To cancel this term by integration by parts, we include the even primitive
\[
 A(u)=L\int_0^u m(t)h(t)\dD t
\]
in the even part of $r$. In the coupling to the even part of $w$ this leaves $h'-LmA$. We therefore apply \namedref{Lemma}{l:odd} to the odd function
\[
 v(u)=h(u)-L\int_0^u m(t)A(t)\dD t .
\]
Here and below we may take $h$ to be an odd trigonometric polynomial, as will be the case in the finite sections. Then $A$ is periodic by oddness of $mh$, and the single condition $\int mA=0$ makes $v$ periodic.

Integration by parts gives
\[
 L\int m(h^2+A^2)=-\ip A{v'}\le |A|_{\ds}|v|_{\ds}.
\]
On the other hand, since $\ds A=-\HH A'$ and $b=1/m$, \namedref{Lemma}{l:hilbert} implies
\[
 |A|_{\ds}^2\lesssim
 \norm{\sqrt m A}_2\norm{\sqrt b A'}_2
 \le \frac L2\int m(h^2+A^2).
\]
Consequently
\begin{equation}\label{e:primitive}
 L\int m(h^2+A^2)\lesssim |v|_{\ds}^2.
\end{equation}
In particular $|v|_{\ds}=0$ implies $h=0$.

\begin{lemma}\label{l:control}
For some $\beta>0$, after imposing a bounded number of linear conditions on odd $h$, including $\int mA=0$, we have
\begin{equation}\label{e:control}
 \int Vh^2\le(1-\beta)|v|_{\ds}^2
\end{equation}
in the range of \eqref{e:index2}. The number of conditions and $\beta$ are independent of $L$ and of the wave.
\end{lemma}
\begin{proof}
Impose the $n_0$ conditions of \namedref{Lemma}{l:odd} on $v$. The desired estimate then follows if we can control $h-v$ near the crest and $h$ away from it. To see where the two estimates should meet, observe that $V/m\lesssim |u|^{-1/3}$ by \eqref{e:b} and \eqref{e:V}. Thus for $R=K L^{-3}<r_*$,
\[
 \int_{|u|\ge R}Vh^2\lesssim R^{-1/3}\int mh^2
 \lesssim K^{-1/3}|v|_{\ds}^2 .
\]
Fix $K$ so large that this is at most $\eta|v|_{\ds}^2/4$, increasing $L_0$ if necessary.

For $0<u<r_*$ we have
\[
 C^{-1}u(\delta+u)^{-2/3}\le\int_0^u m(t)\dD t\le Cu(\delta+u)^{-2/3},
\]
and
\[
 V(u)\int_0^u m(t)\dD t\lesssim m(u).
\]
Divide $[0,R]$ into $n$ intervals of equal $m\dD u$ measure. Impose $\int_I mA=0$ on each of these intervals. Denote the left endpoint of $I$ by $a$. The preceding intervals then contribute zero to $h-v$ on $I$. By Cauchy--Schwarz, for $u\in I$,
\[
 V(u)|h(u)-v(u)|^2
 =L^2 V(u)\left|\int_a^u mA\right|^2
 \lesssim L^2 m(u)\int_I mA^2 .
\]
Since $L\int_I m\lesssim K^{1/3}/n$, integration and summation give
\[
 \int_{|u|<R} V|h-v|^2
 \lesssim\frac{K^{1/3}}{n}\,L\int mA^2
 \lesssim\frac{K^{1/3}}{n}|v|_{\ds}^2 .
\]
The triangle inequality in $L^2(V\dD u)$ on $|u|<R$ now yields \eqref{e:control} upon choosing $n$ so large that
$(\sqrt{1-\eta}+C K^{1/6}/\sqrt n)^2+\eta/4<1$.
\end{proof}

\subsection{A negative subspace}

We now choose both components of a trial vector for \eqref{e:form}. Denote the odd and even parts by subscripts $o,e$. For $h$ satisfying the preceding conditions, take an arbitrary odd $w_o$ and an even $f$ with $\int mf=0$. We set
\begin{equation}\label{e:graph}
 r_o=h,\qquad r_e=f+A,\qquad w_e=-\ds^{-1}(v'-Lmf).
\end{equation}
Indeed the terms involving $w_e$ are $|w_e|_{\ds}^2+2\ip{v'-Lmf}{w_e}$, and $v'-Lmf$ has zero mean. The choice in \eqref{e:graph} minimizes this expression. Since $\ip A{w_o'}=-L\ip{mh}{w_o}$, we obtain
\begin{equation}\label{e:exact}
 Q_L=\int Vh^2-\int V(f+A)^2-|v'-Lmf|_{\ds^{-1}}^2
       -|w_o|_{\ds}^2+2\ip f{w_o'} ,
\end{equation}
where $|g|_{\ds^{-1}}^2=\ip g{\ds^{-1}g}$. In particular, when $f=0$, the two odd inputs already give a negative form by \eqref{e:control} and $|v'|_{\ds^{-1}}=|v|_{\ds}$. The question is how many further independent directions $f$ we can admit.

Choose $\rho=\eps L^{-3}$ with $\eps>0$ small and fixed, and take $c_0<\eps/2$ in \eqref{e:index2}. On $\delta<|u|<\rho$ the weight $V$ is comparable to $1/|u|$. To take advantage of this fact, fix a nonzero $\chi\in C_c^\infty(0,1)$ and choose disjoint intervals $(a_i,\mathrm{e}^T a_i)$ in $(\delta,\rho)$, starting with $a_1=\delta$ and successively taking $a_{i+1}=\mathrm{e}^T a_i$ as long as the next interval fits. For
\[
 f_i(u)=\chi\left(\frac{\log(|u|/a_i)}{T}\right),\qquad
 f=\sum_i t_i f_i ,
\]
we have
\[
 |f|_{\ds}^2\le\frac{\pi}{T}\int_0^1|\chi'|^2\sum_i t_i^2,
 \qquad \int Vf^2\gtrsim T\int_0^1|\chi|^2\sum_i t_i^2 .
\]
Following Shargorodsky \cite{shar}, we bound the nonlocal form by a local one. Here we use the Dirichlet principle. Extend each $f_i$ radially to the corresponding lower half-annulus. The supports are disjoint, and the energy of the harmonic extension cannot exceed that of this trial extension. Fix $T$ large enough that $2|f|_{\ds}^2\le\frac14\int Vf^2$. The condition $\int mf=0$ costs at most one dimension. Thus the dimension of the resulting space of $f$'s is at least $T^{-1}\log(\rho/\delta)-2$.

We estimate the two mixed terms involving $f$ and $h$ in \eqref{e:exact}. Since $A(0)=0$, the same weighted Cauchy--Schwarz estimate as in \namedref{Lemma}{l:control} gives
\[
 \int_{|u|<\rho}VA^2
 \lesssim L^2\left(\int_0^\rho m\right)\left(\int_0^\rho mh^2\right)
 \lesssim\eps^{1/3}|v|_{\ds}^2 .
\]
For the term involving $mf$, subtract the mean $\phi_I$ of a test function $\phi$ on $I=(-\rho,\rho)$. Since $\int mf=0$ and $m^2/V\lesssim |u|^{-1/3}$,
\[
 |L\ip{mf}{\phi}|^2\lesssim L^2\int Vf^2
    \int_I |u|^{-1/3}|\phi-\phi_I|^2\dD u
 \lesssim L^2\rho^{2/3}|\phi|_{\ds}^2\int Vf^2 .
\]
For the last inequality we use $|u|^{-1/3}\in L^2(-1,1)$ and the embedding $H^{1/2}(-1,1)\hookrightarrow L^4(-1,1)$ \cite{dpv}. The mean has been subtracted, so the fractional seminorm controls the full norm on this interval. The seminorm is invariant under dilation, and rescaling the weighted integral to $I$ gives the factor $\rho^{2/3}$. By duality, $|Lmf|_{\ds^{-1}}^2\lesssim\eps^{2/3}\int Vf^2$.

Restricting the potential integral to $|u|<\rho$ and applying the last two estimates, we find
\begin{align*}
 \int V(f+A)^2 &\ge \tfrac12\int Vf^2-C\eps^{1/3}|v|_{\ds}^2,\\
 |v'-Lmf|_{\ds^{-1}}^2 &\ge(1-\beta/4)|v|_{\ds}^2
                   -C_\beta\eps^{2/3}\int Vf^2 .
\end{align*}
Finally $2|\ip f{w_o'}|\le 2|f|_{\ds}^2+|w_o|_{\ds}^2/2$. Inserting these bounds and \eqref{e:control} into \eqref{e:exact}, we conclude that for sufficiently small $\eps$ and some $c_{\rm neg}>0$,
\begin{equation}\label{e:neg}
 Q_L\le -c_{\rm neg}\left(|v|_{\ds}^2+\int Vf^2+|w_o|_{\ds}^2\right).
\end{equation}

\begin{proof}[Proof of \namedref{Proposition}{p:real}]
To pass from \eqref{e:neg} to the finite sections in \eqref{e:index}, fix a wave and a value of $L$ as in \eqref{e:index2}. By \eqref{e:primitive} and $h'=v'+LmA$,
\[
 \norm h_{H^{1/2}}\lesssim \norm h_2+|v|_{\ds}+L\norm{mA}_2
 \le C_{\delta,L}|v|_{\ds} .
\]
Together with the Poincar\'e inequality for $w_o$ and the finite dimension of the space of $f$'s, this shows that $-Q_L$ bounds the squared $H^{1/2}$ norms of the three inputs from below by a positive multiple, possibly depending on the wave and on $L$.

Restrict $h,w_o$ to the first $n$ sine modes and project the output of \eqref{e:graph} onto $P_n\mathcal X$. The odd parts remain unchanged. For the even parts we have
\[
 r_e=f+A,\qquad w_e=-\HH h+\ds^{-1}(LmA+Lmf).
\]
Here $\HH h$ already belongs to the finite section. The remaining terms depend compactly on the inputs in $H^{1/2}$. Indeed, $A'=Lmh$ and $A(0)=0$ give a gain of one derivative, and $f$ ranges over a finite-dimensional space. Hence the projection error tends to zero uniformly on the unit ball of the inputs. For all sufficiently large $n$, the projected form remains strictly negative on every nonzero input, so the projected map is injective. Its range has dimension at least
\[
 2n+T^{-1}\log(\rho/\delta)-C .
\]
Subtracting $2n$ gives \eqref{e:index2}, since $\rho=\eps L^{-3}$. Although the required truncation may depend on the wave and $L$, the number of constraints is uniform.

Choose $0<\tau_0<c_0^{1/3}$ so small that $a_2\log(\tau_0^{-3})-C>1$. For sufficiently small $\delta$, $L=\tau_0\delta^{-1/3}$ exceeds $L_0$. If $L$ is an eigenvalue, the assertion follows. Otherwise \eqref{e:index2} gives $I_L>1$, while \namedref{Lemma}{l:index} gives index one for large positive parameters. Local constancy forces a real eigenvalue above $L$. Since $q_0=(3c\delta)^{1/3}$ and $c$ is bounded away from zero, this proves the proposition.
\end{proof}

\subsection{Counting crossings}

The preceding proof used only the fact that the index changes. The size of the change gives more information.

\begin{proposition}\label{p:threshold}
There are $L_0,c_0,a_2,C>0$ independent of the wave near the extreme end such that, for $L\ge L_0$ and $\delta L^3\le c_0$,
\begin{equation}\label{e:threshold}
 \sum_{\lambda\in\Sigma_0\cap(L,\infty)}\dim\ker T_\lambda
       \ \ge\ a_2\log\frac1{\delta L^3}-C .
\end{equation}
Here $(L,\infty)$ is a real interval and the count uses geometric multiplicities.
\end{proposition}
\begin{proof}
The sum is finite for each fixed wave by compact resolvent and \eqref{e:upper}. At any real eigenvalue $\lambda$ we claim that
\[
 |I_{\lambda+}-I_{\lambda-}|\le \dim\ker T_\lambda .
\]
Indeed $J_0+K_\lambda$ is self-adjoint and Fredholm. Choose $0<d<1/2$ so that zero is its only spectral point in $[-2d,2d]$. For $L$ sufficiently close to $\lambda$ and $n$ sufficiently large, the extended compressions $J_0+P_nK_LP_n$ have precisely $\dim\ker T_\lambda$ eigenvalues in $(-d,d)$, counted with multiplicity, and none at the endpoints. This follows by norm convergence of the contour projections and stability of their ranks \cite{kato}. The omitted modes have eigenvalues $\pm1$, so the entire group belongs to the finite section. The number below $-d$ in that section is constant throughout the interval of parameters. Taking nonspectral values on either side of $\lambda$ and passing to the stabilized indices gives the claim. The real nullity equals the complex dimension of the complexified kernel. This argument allows crossings of either sign and arbitrary order of contact.

For $L\notin\Sigma_0$, summing the jump bounds up to a parameter where the index equals one gives a lower bound of $|I_L-1|$ for the left side of \eqref{e:threshold}. Now apply \eqref{e:index2} and absorb a constant. After decreasing $c_0$, we can approach a spectral $L$ from above by nonspectral values within the original range. The strict count is constant along that approach for sufficiently small increments, proving \eqref{e:threshold} also in this case.
\end{proof}

\section{The limiting spectral problem at the crest}\label{sec:limit}

By \namedref{Proposition}{p:real}, a periodic disturbance can grow at a rate comparable to $q_0^{-1}$. We now ask what happens to this instability when the disturbance is allowed to have an arbitrary Floquet exponent. The answer rests on two properties of the spectral problem. On the time scale $q_0$ the distance between consecutive crests, measured in travel time, tends to infinity. Moreover, on this scale the frequencies of all disturbances with growth rate bounded away from zero remain bounded. We shall use the first property to identify the limiting problem and the second to pass from convergence on bounded sets to the assertions of \cref{t:main,t:rank}.

\subsection{The operator on the line}

We retain the coordinate $x=u/\delta$ of \namedref{Proposition}{p:unique}. In \eqref{e:spec} the coefficient of $\lambda$ after multiplication by $\delta$ is $\delta m(\delta x)$, whose value at the crest is $q_0/3$. Thus, for $\alpha=q_0\lambda$, the same expression
$\alpha M(x)-\p_x$ occurs in both equations, where
\begin{equation}\label{e:scale}
 M(x)=\frac{\delta m(\delta x)}{q_0}
     =\frac13\left(\frac{\delta}{F(\delta x)}\right)^{2/3}.
\end{equation}
To compare the transport of the two components on waves of different heights, it is convenient to measure travel time from the crest in units of $q_0$. In this coordinate
\[
 y=\frac1{q_0}\int_0^u m(v)\dD v=\int_0^x M(v)\dD v,
 \qquad M^{-1}\p_x=\p_y .
\]
Write $x=X_\delta(y)$ for the inverse travel map, reserving $X(u)$ for the horizontal position on the free surface. Over one period we have
\[
 X_\delta(y+T)=X_\delta(y)+\ell,\qquad
 \ell=\frac{2\pi}{\delta},\qquad T=\int_{-\ell/2}^{\ell/2}M(x)\dD x .
\]
Dividing both equations by $M$, we obtain the eigenvalue problem at $\alpha$ for
\begin{equation}\label{e:travel}
 \mathcal A_{\delta,\mu}
 \begin{pmatrix}r\\w\end{pmatrix}=\begin{pmatrix}\p_y r+\widetilde{\ds}w\\\p_y w-Cr\end{pmatrix},
 \quad
 \widetilde{\ds}=M^{-1}|D_x|,\quad C(y)=\frac{\delta V(\delta x)}{M(x)}.
\end{equation}
In this formula $|D_x|$ acts in the stretched conformal coordinate before we evaluate at $x=X_\delta(y)$. The boundary condition over the interval $(-T/2,T/2)$ has multiplier $\mathrm{e}^{2\pi\ii\mu}$. We use $L^2(\dD y)^2$ with domain $(H^1_\mu)^2$. For each fixed wave, composition with $u=\delta X_\delta(y)$ is an isomorphism of the corresponding $L^2$ and $H^1$ spaces. Thus $\sigma(\mathcal A_{\delta,\mu})=q_0\Sigma_\mu$, including algebraic multiplicities. We shall use this similarity only for a fixed $\delta$.

On $|x|\le\ell/2$, \namedref{Lemma}{l:wave} gives
\[
K^{-1}(1+|x|)^{-2/3}\le M\le K(1+|x|)^{-2/3},
\]
\[
K^{-1}(1+|x|)^{-1}\le\delta V(\delta x)\le K(1+|x|)^{-1}.
\]
Here and below, $K\ge1$ denotes a uniform comparison constant, distinct from the coefficient $C(y)$, and may change from one estimate to another. Integration yields $K^{-1}(1+|y|)^3\le1+|x|\le K(1+|y|)^3$ and, in particular, $K^{-1}\delta^{-1/3}\le T\le K\delta^{-1/3}$. Let $d_y=1+\dist(y,T\Z)$, so $d_y=1+|y|$ in the central cell. Differentiation by $M^{-1}\p_x$ gives
\begin{align}
 K^{-1}d_y^2\le X_\delta'&\le Kd_y^2,& |\p_y^k X_\delta|&\lesssim_k d_y^{3-k},\notag\\
 K^{-1}d_y^{-1}\le C&\le Kd_y^{-1},& |\p_y^k C|&\lesssim_k d_y^{-1-k},\qquad k\ge1 .\label{e:travelbounds}
\end{align}
Since $V=\cos\theta/(3F)-\theta'$, the convergence in \namedref{Proposition}{p:unique} implies
\[
 M\longrightarrow M_*=\tfrac13 P^{-2/3},\qquad
 X_\delta\longrightarrow X_*,\qquad
 C\longrightarrow C_*=
 \left[\frac{1}{M_*}\left(\frac{\cos\Theta}{3P}-\Theta'\right)\right]\circ X_*
\]
in $C^\infty_{\rm loc}(\R)$. Here $X_*$ is the inverse of $x\mapsto\int_0^x M_*(v)\dD v$. The estimates \eqref{e:travelbounds} carry over to the limit with $d_y=1+|y|$. Replacing the coefficients in \eqref{e:travel} by their limits gives the operator $\mathcal A_*$ on $L^2(\R)^2$ with domain $H^1(\R)^2$.

To justify this definition, observe that on the line a function square integrable in $y$ need not be square integrable in $x$. We shall therefore express the nonlocal term as a bounded perturbation of $L_y=|D_y|$. The same argument applies to the cell and to the line. For $X=X_\delta$ or $X=X_*$, respectively, we have
\begin{align}
 \widetilde{\ds}&=L_y+\mathcal E,\qquad
 \mathcal E f(y)=-\frac1\pi\int_\R e(y,z)f(z)\dD z,\notag\\
 e(y,z)&=\frac{X'(y)X'(z)}{(X(y)-X(z))^2}-\frac1{(y-z)^2},
 & |e(y,z)|&\lesssim(1+|y-z|)^{-2}.\label{e:diffkernel}
\end{align}
In the cell formula $f$ is extended quasiperiodically to the line.

Indeed, Taylor expansion at $y$ cancels both singular terms of orders two and one in the difference of kernels. The bound for $|y-z|\le1$ follows from \eqref{e:travelbounds}, since the derivatives up to order three on this interval are bounded by a fixed multiple of $X'(y)$. For larger separations we use
\[
 \frac{|X(y)-X(z)|}{|y-z|}\gtrsim\max\{X'(y),X'(z)\}.
\]
If $|y-z|\le\max(d_y,d_z)/2$, this follows from the Lipschitz bound for the distance function. Otherwise, on an interval of length $|y-z|\le T$ at least half of the interval lies at distance at least $|y-z|/8$ from the crests. For longer intervals one can integrate over the full periods they contain. The same argument on the line uses only the distance to zero.

For a smooth function, compactly supported in the case of the line, the principal value formula for $|D|$ pairs the respective kernels with $(f(y)-f(z))/\pi$. The principal value is unchanged if the symmetric exclusion is made in $y$, since the two excluded lengths in $x$ have ratio tending to one. Moreover,
\[
 \begin{aligned}
 \int_{|z-y|>\eps}\frac{X'(y)X'(z)}{(X(y)-X(z))^2}\dD z
 &=X'(y)\left(\frac1{X(y)-X(y-\eps)}+\frac1{X(y+\eps)-X(y)}\right)\\
 &=\frac2\eps+O_y(\eps).
 \end{aligned}
\]
Thus $\int_\R e(y,z)\dD z=0$, which proves the formula for $\mathcal E$. Schur's test \cite{dz} gives $\norm{\mathcal E}_{2\to2}\lesssim1$, also on the cell by summing the absolute kernel over translates. On bounded intervals of $y,z$ the central kernel converges uniformly, while the remaining translates together contribute $O(T^{-2})$, independently of $\mu$. Symmetry of the kernel and the conjugate phase factors for opposite translates give self-adjointness of $\mathcal E$. Consequently \eqref{e:diffkernel} defines $\widetilde{\ds}$ on the line by continuity from $H^1$ to $L^2$, and the operator is self-adjoint with domain $H^1$ on the line and $H^1_\mu$ on the cell.

\subsection{A bound on the temporal frequencies}

The estimate \eqref{e:upper} bounds the real part of $\alpha$. In order to locate the fastest growing disturbances by examining bounded subsets of the spectral plane, we also need to control its imaginary part.

\begin{lemma}\label{l:high}
For each $\kappa>0$ there exists $A_\kappa$ such that every eigenvalue with $\Res\alpha\ge\kappa$ satisfies $|\alpha|\le A_\kappa$, both for $\mathcal A_*$ and for $\mathcal A_{\delta,\mu}$ with $\delta$ sufficiently small and arbitrary $\mu$. For a fixed smooth wave the corresponding bound is locally uniform in smooth families of waves.
\end{lemma}
\begin{proof}
Normalize the eigenfunction so that
\[
 \int C|r|^2+\norm{L_y^{1/2}w}_2^2=1.
\]
Indeed the only possible obstruction would be $r=0$ and $w$ constant, which \eqref{e:travel} excludes. Since $\norm{Cr}_2\lesssim1$, the second equation $(\alpha-\p_y)w=-Cr$ gives $\norm w_2\lesssim1/\kappa$. Thus $w$ is bounded in $H^{1/2}$ and $\alpha w=w'-Cr$ is bounded in $H^{-1/2}$. Interpolation yields
\begin{equation}\label{e:wsmall}
 \norm w_2\lesssim_\kappa |\alpha|^{-1/2}.
\end{equation}

We now choose a weight $g$ so that the derivative of $C$ drops out of the energy estimate near the crest. For $R\ge2$ take $g=C^{-1/2}$ on $|y|\le R$ and $g=\sqrt R$ for $|y|\ge2R$, interpolating by a fixed smooth cutoff in $y/R$. In the cell case take $T>4R$ and extend $g$ periodically. By \eqref{e:travelbounds}, $g\ge c_g>0$ independently of $R$ and
\[
 |gC'+2g'C|\lesssim R^{-1/2}C .
\]
The expression on the left vanishes for $|y|\le R$. For $s=1/2,1$, the commutator $[L_y^s,g]$ is bounded on $L^2$ by a constant depending only on $R$. In fact the difference of the two symbol values is bounded by the $s$th power of the frequency difference, independently of the phase. Integration by parts on the support of $g-\sqrt R$ gives
$\sum\limits_{j} |2\pi j/T|^s|\widehat{(g-\sqrt R)}_j|\lesssim_R1$. On the line we use the analogous Fourier integral.

The term containing $g'$ in the following energy cancels the contribution of transport to the derivative of the weighted $w$ term. Set
\[
 E_g=\int gC|r|^2+\Res\ip w{gL_y w+g'r}.
\]
Commuting $L_y^{1/2}$ through $g$ and using the lower bound for $C$ on the support of $g'$ yields $E_g\ge c_g-O_R(\norm w_2)$. Substitution from \eqref{e:travel} and integration by parts give
\begin{align*}
 2(\Res\alpha)E_g
   &=-\int(gC'+2g'C)|r|^2-\Res\ip{[L_y,g]w}{Cr}\\
   &\quad+2\Res\ip{gCr}{\mathcal E w}
              +\Res\ip w{g'\mathcal E w-g''r}.
\end{align*}
Indeed $\p_y$ commutes with $L_y$, so transport in $\Res\ip w{gL_yw}$ contributes $-\Res\ip w{g'L_yw}$. The term $L_yw$ in the equation for $r$ gives its opposite in $\Res\ip w{g'r}$. Approximation in $H^1$ justifies these identities on the line.

The right hand side is bounded by a fixed multiple of $R^{-1/2}$ plus $O_R(\norm w_2)$. Choose $R$ so large that the first bound is less than $\kappa c_g/2$. In view of \eqref{e:wsmall}, for $|\alpha|$ sufficiently large this contradicts $\Res\alpha\ge\kappa$. For a fixed smooth wave take $g=C^{-1/2}$ on the whole cell. The constants are then locally uniform in the wave.
\end{proof}

\subsection{Convergence of the unstable spectrum}

The decay of $C$ away from a crest in \eqref{e:travelbounds} allows us to reduce spectral convergence to a compactness argument. To see how $C$ enters, take $\Res\alpha>0$ and solve the second row of the resolvent equation with data $(f,h)$ first. We obtain
\begin{align}
 (1+WC)r &= Sf+Wh,\qquad w=S(h-Cr),\label{e:inv}\\
 S&=(\alpha-\p_y)^{-1},\qquad W=S\widetilde{\ds}S=SL_y S+S\mathcal E S .\label{e:K}
\end{align}
Both $S$ and $W$ map $L^2$ boundedly into $H^1$ locally uniformly in $\alpha$. Thus invertibility of $1+WC$ on $L^2$ gives the full resolvent. A nonzero element of its kernel gives an eigenvector $(r,-SCr)$ in the domain, and every eigenvector is of this form.

For the comparison with the line we restrict inputs to $(-T/2,T/2)$ and extend outputs by zero. All convergence statements in the next lemma are uniform in $\mu$ and locally uniform in the open half-plane $\Res\alpha>0$.

\begin{lemma}\label{l:compact}
The operators $WC$ and $SC$ are compact on the line and on each cell. As $\delta\to0$, their zero extensions converge in operator norm to the corresponding operators on the line. The operators $S,W$ and their adjoints converge strongly.
\end{lemma}
\begin{proof}
We first prove norm convergence of $S$, $SL_y S$ and $\mathcal E$ on inputs supported in any fixed interval $[-R,R]$. For the first operator we have
\[
 Sf(y)=\int_0^\infty \mathrm{e}^{-\alpha t} f(y+t)\dD t
\]
with the prescribed quasiperiodic extension in the cell case. For $SL_yS$ the line kernel is the inverse Fourier transform of
\[
 \frac{|\xi|}{(\alpha-\ii\xi)^2}.
\]
It belongs to $L^2$ by Plancherel's theorem and is $O(|y|^{-2})$ for $|y|\ge1$. Indeed the second distributional derivative of the multiplier is an integrable function on the two open half-lines together with a point mass at zero, with locally uniform bounds on the total variation. Thus the kernel is integrable. Its sum over translates with the corresponding phase factors gives the cell kernel, as one verifies by applying the convolution to each Floquet exponential.

On bounded intervals of the two kernel variables the terms from nonzero translates of $S$ are exponentially small in $T$ and those of $SL_y S$ are together $O(T^{-2})$. For $\mathcal E$ we already established the analogous convergence in \eqref{e:diffkernel}. In each case the limiting kernel on a bounded rectangle is square integrable. For $|z|\le R$ and $2R<|y|\le T/2$, with $R\ge1$, all three kernels are bounded by a constant times $|y|^{-2}$, since $|y-z|\ge |y|/2$ and each translate $z+nT$, $n\ne0$, is at distance at least $|n|T/4$ from $y$ for $T>4R$. The line kernels have the same bound for all $|y|>2R$. Hence the $L^2$ norms of the kernels on $|z|\le R$, $|y|>A$ tend to zero uniformly as $A\to\infty$. This proves the asserted norm convergence on localized inputs, as well as compactness of the localized operators. Interchanging the kernel variables and taking complex conjugates gives the same estimates on bounded rectangles and on the tails for the adjoints.

The uniform $L^2$ bounds now imply strong convergence by density, also for $W$ and its adjoint by \eqref{e:K}. For the product $S\mathcal E S$, convergence in norm on localized inputs follows by first restricting the output of the rightmost $S$ to a larger interval, and then doing the same for $\mathcal E$. The preceding tail bounds make both errors arbitrarily small. Finally, $C$ converges uniformly on every fixed interval and $\sup_{|y|>R}C(y)\lesssim R^{-1}$ in the central cell and on the line. This proves norm convergence and compactness of $SC$ and $WC$ by truncating their inputs at $R$ and letting $R\to\infty$. On each fixed cell compactness also follows from the gain of one derivative.
\end{proof}

For large positive real $\alpha$, $\norm S\le1/\alpha$ and $\norm{SL_yS}\le1/(2\alpha)$ by the Fourier multiplier above. Thus $\norm{WC}<1$. Formula \eqref{e:inv} then gives a bounded inverse into the domain, proving that the line realization is closed with graph norm equivalent to the $H^1$ norm. Since $WC$ is compact and holomorphic in $\alpha$, the analytic Fredholm theorem \cite{dz} gives a meromorphic inverse of $1+WC$ in the open right half-plane, with finite-rank principal parts. By \eqref{e:inv} the full resolvent has the same property. In particular every spectral point in this half-plane is an isolated eigenvalue of finite algebraic multiplicity.

\begin{proposition}[Uniform spectral projections]\label{p:proj}
Every compact subset of $\{\Res\alpha>0\}\setminus\sigma(\mathcal A_*)$ is eventually free of scaled cell spectrum for all $\mu$. Let $\Omega$ be a bounded Jordan domain with piecewise smooth boundary, closure in the open right half-plane and boundary disjoint from $\sigma(\mathcal A_*)$. Write $\Pi_{\delta,\mu}(\Omega),\Pi_*(\Omega)$ for the Riesz projections and $J_\delta$ for extension by zero from the central cell. Then
\begin{equation}\label{e:projection}
 \sup_\mu\norm{J_\delta\Pi_{\delta,\mu}(\Omega)J_\delta^*-\Pi_*(\Omega)}_{L^2\to L^2}
 \longrightarrow0 .
\end{equation}
In particular the total algebraic multiplicity in $\Omega$ is eventually the same for the line and for every phase.
\end{proposition}
\begin{proof}
On compact subsets of the limiting resolvent set in the open right half-plane, \namedref{Lemma}{l:compact} gives norm convergence of $(1+WC)^{-1}$, extended by the identity outside the cell. This proves the first assertion and, by \eqref{e:inv}, uniform boundedness of the resolvents from $L^2$ to the respective $H^1$ spaces.

For \eqref{e:projection} we use the contour formula for the Riesz projection \cite{kato}. In the small-amplitude problem this construction isolates a group of eigenvalues near zero on a fixed cell \cite{bmvfd}. Here the cell expands, and only the part of the resolvent contributing to the projection needs to converge in norm. We integrate along $\p\Omega$ with positive orientation. The part $(Sf+Wh,Sh)$ is analytic throughout $\Omega$ and integrates to zero. By \eqref{e:inv} the remaining part is
\[
 -\begin{pmatrix}WC\\SC\end{pmatrix}(1+WC)^{-1}(Sf+Wh).
\]
The two operators in the column are compact and converge in norm. The adjoints of the operators to their right converge strongly. Approximating the limiting compact operators by finite-rank operators gives norm convergence of the product, uniformly on the contour. This proves \eqref{e:projection}. For small $\delta$ the two projections on the line differ by less than one in norm. Each is then injective on the range of the other, so their ranks agree \cite{kato}. This gives the multiplicity assertion.
\end{proof}

We can now pass from a bounded region of the spectral plane to an entire half-plane to the right of the imaginary axis. Here the frequency estimate of \namedref{Lemma}{l:high} is essential.

\begin{proof}[Proof of \cref{t:main}]
By \namedref{Proposition}{p:real} and \eqref{e:upper}, the periodic scaled spectrum meets a fixed compact subinterval of $(0,\infty)$ for every sufficiently small $\delta$. Fix such a wave and choose phases $\mu_n$ and temporal eigenvalues $\lambda_n\in\Sigma_{\mu_n}$ with $\Res\lambda_n\to\Gamma$. Since $\Gamma>0$, \namedref{Lemma}{l:high} bounds $q_0\lambda_n$ and hence $\lambda_n$ at this fixed wave. Compactness of the Floquet circle and closedness of the spectral graph in \cref{sec:wave} now give a limiting phase and eigenvalue attaining $\Gamma$.

Returning to the periodic scaled spectrum, any accumulation point of the eigenvalues in the fixed real interval as $\delta\to0$ belongs to $\sigma(\mathcal A_*)$ by \namedref{Proposition}{p:proj}. Thus the limiting operator has a positive real eigenvalue. Since the spectrum in each half-plane $\Res\alpha\ge\kappa>0$ is bounded and discrete, the spectral bound
\[
 \kappa_*=\max\{\Res\alpha:\alpha\in\sigma(\mathcal A_*)\}
\]
is finite, positive and attained.

Take a disk of arbitrarily small radius around a point with real part $\kappa_*$, with closure in the open right half-plane and boundary in the resolvent set. By \namedref{Proposition}{p:proj} the disk contains a scaled eigenvalue for every phase when $\delta$ is small. Hence $\liminf_{\delta\to0}\inf_\mu q_0\Gamma_\mu\ge\kappa_*$. On the other hand, if for some $\eps>0$ there were scaled eigenvalues with real parts at least $\kappa_*+\eps$ for a sequence of waves approaching the extreme wave, then \namedref{Lemma}{l:high} would give a convergent subsequence regardless of the phases. Its limit would belong to $\sigma(\mathcal A_*)$, a contradiction. This proves \eqref{e:prefactor}. Combining it with \eqref{e:steep} gives \eqref{e:main} and \eqref{e:equiv}.
\end{proof}

\begin{proof}[Proof of \cref{t:rank}]
For each $h>0$, \namedref{Lemma}{l:high} and discreteness give $N_*(h)<\infty$. If no limiting eigenvalue has real part $h$, take a rectangle with left edge on $\Res\alpha=h$ and remaining edges beyond the bound in that lemma. Applying \namedref{Proposition}{p:proj} to the rectangle proves \eqref{e:count}.

To obtain a lower bound for the number of \emph{real} eigenvalues, apply \eqref{e:threshold} at $L=2h/q_0$. For every sufficiently small fixed $h>0$ and all sufficiently small $\delta$ we have
\[
 L\ge L_0,\qquad \delta L^3=\frac{8h^3}{3c}\le c_0 ,
\]
since $c$ stays bounded away from zero. Hence \eqref{e:threshold} and \eqref{e:upper} give at least $3a_2\log(1/h)-O(1)$ real eigenvalues of the scaled periodic problem in $[2h,B]$, counted geometrically, for a fixed upper bound $B$ independent of $h$ and $\delta$.

Surround the finitely many real eigenvalues of $\mathcal A_*$ in $[2h,B]$ by disjoint disks in $\Res\alpha>h$, each containing only its center from the limiting spectrum and with boundary in the resolvent set. The uncovered part of the real interval is compact and eventually contains no scaled cell eigenvalues by \namedref{Proposition}{p:proj}. The sum of the limiting ranks in the disks therefore dominates the geometric count just obtained. Since the centers are real, each limiting rank contributes to the real count in \eqref{e:linecount}. This proves the estimate for small $h$ and hence, on increasing $C$, for $0<h<1$. Finiteness above each positive threshold and finite multiplicities give the asserted accumulation at zero.

Finally, for any fixed $j$ choose $0<h_-<\kappa_j<h_+$ arbitrarily close to $\kappa_j$ and unequal to the real parts of all limiting eigenvalues. Then $N_*(h_-)\ge j$ and $N_*(h_+)<j$, even if several eigenvalues have the same real part. By \eqref{e:count} we have $h_-<q_0\Gamma_{\mu,j}\le h_+$ for every phase as soon as $\delta$ is sufficiently small. This proves \eqref{e:rank}, and \eqref{e:steep} gives its steepness version.
\end{proof}

There is also a geometric way to express the growth rate. At the crest, where the slope vanishes, the radius of curvature can be read off from the derivative of the limiting angle.

\begin{corollary}\label{c:radius}
Let $R_c$ be the radius of curvature of the free surface at the crest. Then
\[
 \frac{R_c}{q_0^2}\longrightarrow\frac1{3\Theta'(0)},\qquad
 \sqrt{R_c}\,\Gamma\longrightarrow\frac{\kappa_*}{\sqrt{3\Theta'(0)}} .
\]
\end{corollary}
\begin{proof}
The arclength derivative of the inclination at the crest has magnitude $q_0\theta'(0)/c$. Hence $R_c/q_0^2=1/(3\delta\theta'(0))$. The lower angle bound in the proof of \namedref{Lemma}{l:wave} gives $\delta\theta'(0)\gtrsim1$. Smooth convergence in \namedref{Proposition}{p:unique} and \eqref{e:prefactor} yield the result.
\end{proof}

\subsection{Dependence on the Floquet exponent}\label{sub:bands}

By \cref{t:rank}, periodic and antiperiodic perturbations have the same limiting scaled growth rates. How far apart can the corresponding eigenvalues be on a given wave? In comparing two Floquet exponents, the contribution to the integral kernel from the central period cancels. The other crests are spaced $2\pi/\delta$ apart in the $x$ coordinate. The inverse square decay of the kernel of $|D_x|$ at this distance accounts for the power of $\delta$ in the following result.

\begin{theorem}[Variation of an unstable cluster]\label{t:bands}
Let $\Omega$ be an open disk with closure in $\{\Res\alpha>0\}$ and suppose that the only point of $\sigma(\mathcal A_*)$ in $\overline\Omega$ is an eigenvalue $\alpha_*\in\Omega$ of algebraic multiplicity $m$. For all sufficiently small $\delta$ and every Floquet exponent $\mu$, the set $E_\mu=\Omega\cap\sigma(\mathcal A_{\delta,\mu})$ contains $m$ eigenvalues counted with algebraic multiplicity. The Hausdorff distance between the underlying sets satisfies
\begin{equation}\label{e:bandwidth}
 \sup_{\mu,\nu\in\R/\Z}\dist_{\rm H}(E_\mu,E_\nu)
 \ \lesssim_\Omega\ T^{-6/m}\ \lesssim_\Omega\ q_0^{6/m}.
\end{equation}
\end{theorem}

Here $T^{-6/m}$, $\delta^{2/m}$ and $q_0^{6/m}$ are bounded above and below by positive constant multiples of one another, by the bounds on $T$ and \eqref{e:delta}. Thus for a simple limiting eigenvalue the variation of the original temporal eigenvalue $\lambda=\alpha/q_0$ is $O(q_0^5)$. This estimate does not require a rate of convergence of the wave profile.

\begin{proof}
The count follows from \namedref{Proposition}{p:proj}. On the interval $I_T=(-T/2,T/2)$, write $S_\mu,W_\mu$ for the operators in \eqref{e:K} at exponent $\mu$. By \eqref{e:inv}, for $\alpha\in\Omega$ the eigenvalue problem reduces to
\[
 r=-W_\mu Cr,\qquad w=-S_\mu Cr,\qquad r\ne0.
\]
We shall estimate the error made by replacing $W_\mu$ by $W_\nu$ in the first equation, uniformly for $\alpha\in\overline\Omega$.

Let $K_\delta(y,z;\alpha)$ be the kernel of $S(L_y+\mathcal E)S$ on the line, with the inverse travel map $X_\delta$ in \eqref{e:diffkernel}. It is invariant under simultaneous translation of $y,z$ by $T$. We claim that for $h=|y-z|\ge1$,
\begin{equation}\label{e:bandkernel}
 |K_\delta(y,z;\alpha)|\lesssim h^{-2},\qquad
 |K_\delta(y,z;\alpha)|\lesssim
 \frac{d_y^2d_z^2}{h^2\min(h,T)^4}.
\end{equation}
For $h<1$ the integrals of $|K_\delta|$ in either variable are uniformly bounded. Indeed the convolution kernel of $SL_yS$ is in $L^2$ by the proof of \namedref{Lemma}{l:compact}, and the kernel of $S\mathcal E S$ is bounded by \eqref{e:diffkernel}.

To prove \eqref{e:bandkernel}, fix the separation $h\ge1$ and multiply each transport kernel $\mathrm{e}^{-\alpha t}\one_{t>0}$ by $\chi(t/h)$, where $\chi\in C_c^\infty((-1/4,1/4))$ equals one near zero. This ensures that the two arguments of the nonlocal kernel remain at least $h/2$ apart. The discarded transport kernel and its first two derivatives have $L^1$ norms $O(\mathrm{e}^{-\eps h})$ for some $\eps>0$. Its Fourier multiplier is consequently $O(\mathrm{e}^{-\eps h}(1+|\xi|)^{-2})$. Since the full and truncated multipliers are both $O((1+|\xi|)^{-1})$, the error in the multiplier of $SL_yS$ has $L^1$ norm $O(\mathrm{e}^{-\eps h})$. For $S\mathcal E S$ direct integration gives the same pointwise error bound.

Away from the diagonal the terms involving $(y+s-z+t)^{-2}$ in $L_y+\mathcal E$ cancel by \eqref{e:diffkernel}. Up to the preceding error, the kernel therefore equals
\begin{equation}\label{e:cutlift}
 -\frac1\pi\int_0^\infty\!\!\int_0^\infty
 \mathrm{e}^{-\alpha(s+t)}\chi(s/h)\chi(t/h)
 \frac{X_\delta'(y+s)X_\delta'(z-t)}{(X_\delta(y+s)-X_\delta(z-t))^2}\dD s\dD t .
\end{equation}
The first estimate in \eqref{e:bandkernel} follows from the bound for the average of $X_\delta'$ used in \eqref{e:diffkernel}. For the second, the integral of $X_\delta'$ over an interval of length $b\ge1/2$ is bounded below by a positive multiple of $b\min(b,T)^2$. Indeed, for $b\le T$ a fixed fraction of the interval lies at distance at least $b/8$ from $T\Z$. For $b\ge T$ use periodicity. By \eqref{e:travelbounds} the numerator is at most a constant times $d_y^2d_z^2(1+s)^2(1+t)^2$, proving the claim.

We return to $I_T$. Continuing the input by the Floquet condition gives the kernel of $W_\mu$ in the form
\begin{equation}\label{e:bandimages}
 K_{\delta,\mu}(y,z;\alpha)=
 \sum_{n\in\Z}\mathrm{e}^{2\pi\ii n\mu}K_\delta(y,z+nT;\alpha).
\end{equation}
For $SL_yS$ this was shown in the proof of \namedref{Lemma}{l:compact}. For $S\mathcal E S$ absolute convergence gives the formula on bounded inputs. The integral bounds in either variable extend it to $L^2$.

We next show that the eigenfunctions have little mass far from the crest. For $0\le p\le3$,
\[
 \norm{d_y^p W_\mu f}_2+\norm{d_y^p W_\mu^*f}_2
 \lesssim \norm{d_y^p f}_2 .
\]
In fact, where $1/2\le d_y/d_z\le2$, the factor $(d_y/d_z)^p$ is bounded and we may use Schur's test \cite{dz}. If $d_y>2d_z$, the Lipschitz property of the distance gives $|y-z-nT|\ge d_y/2$ for every $n$. Using also $|y-z-nT|\ge(|n|-1)T$ for $|n|\ge2$, we obtain from \eqref{e:bandkernel} and \eqref{e:bandimages} that $|K_{\delta,\mu}|\lesssim d_z^2d_y^{-4}$. The square of the weighted kernel is integrable uniformly in $T$ since
\[
 \iint_{\substack{y,z\in I_T\\d_y>2d_z}}
 d_y^{2p-8}d_z^{4-2p}\dD y\dD z
 \lesssim \int_{I_T}d_z^{-3}\dD z\lesssim1 .
\]
Where $d_z>2d_y$, we interchange $y,z$ in the kernel bound and use $(d_y/d_z)^p\le1$. These estimates apply equally to the adjoint. For the limiting operator on the line the same argument uses $d_y=1+|y|$, with $\min(h,T)$ replaced by $h$ in \eqref{e:bandkernel} and only the central term in \eqref{e:bandimages}. The transport resolvent is bounded with each of these weights since $d_y\le(1+t)d_{y+t}$ for $t\ge0$.

Normalize the eigenvector by $\norm r_2=1$. As $C\lesssim d_y^{-1}$, the equation $r=-W_\mu Cr$ gives $\norm{d_y^p r}_2\lesssim\norm{d_y^{p-1}r}_2$ successively for $p=1,2,3$. In view of the equation for $w$ and the Cauchy--Schwarz inequality we have
\begin{equation}\label{e:bandloc}
 \norm{d_y^3r}_2+\norm{d_y^3w}_2\lesssim1,\qquad
 \norm{d_y^{-3}r}_2\gtrsim1 .
\end{equation}
The same estimates hold for the corresponding line eigenvector.

Upon subtracting \eqref{e:bandimages} at two exponents, the term with $n=0$ cancels. If $|y|\le T/4$ or $|z|\le T/4$, then $|y-z-nT|\ge |n|T/4$ for $n\ne0$. Hence \eqref{e:bandkernel} yields
\begin{equation}\label{e:imagedifference}
 |K_{\delta,\nu}-K_{\delta,\mu}|\lesssim T^{-6}d_y^2d_z^2 .
\end{equation}
After multiplication by $d_y^{-3}d_z^{-3}$ the right-hand side has $L^2$ norm $O(T^{-6})$ on this region. On the rest of $I_T^2$ each weight is $O(T^{-3})$ and the unweighted operator bounds suffice. Thus
\begin{equation}\label{e:phaseerror}
 \norm{d_y^{-3}(W_\nu-W_\mu)f}_2\lesssim T^{-6}\norm{d_y^3 f}_2 .
\end{equation}

To see how the multiplicity enters the estimate, consider the inverse of $1+W_\nu C$. On $\p\Omega$ it is uniformly bounded on $L^2$ by \namedref{Lemma}{l:compact}. For the adjoint equation $g+CW_\nu^*g=f$ we obtain $\norm{d_y^p g}_2\lesssim\norm{d_y^p f}_2$ successively for $p=1,2,3$ as above. Duality therefore gives the inverse bound with weight $d_y^{-3}$. By \eqref{e:inv}, $(1+W_\nu C)^{-1}f$ equals $f$ minus the first component of $(\alpha-\mathcal A_{\delta,\nu})^{-1}(0,Cf)$. The Laurent expansion of the resolvent \cite{kato} shows that each pole has order at most the algebraic multiplicity of the eigenvalue. Indeed, the nilpotent part on its spectral subspace vanishes when raised to the dimension of that subspace. Writing $\alpha_1(\nu),\ldots,\alpha_m(\nu)$ for the eigenvalues in $\Omega$ counted with multiplicity, we see that
\[
 \prod_{j=1}^m(\alpha-\alpha_j(\nu))\,(1+W_\nu C)^{-1}
\]
is holomorphic throughout $\Omega$. The weighted and unweighted norms are equivalent on each fixed cell. The maximum principle applied to scalar pairings gives, for $\alpha\in\Omega\setminus E_\nu$,
\[
 \norm{d_y^{-3}(1+W_\nu C)^{-1} f}_2
 \lesssim_\Omega \dist(\alpha,E_\nu)^{-m}\norm{d_y^{-3}f}_2 .
\]
For $\alpha\in E_\mu\setminus E_\nu$ we apply this inequality to
\[
 (1+W_\nu C)r=(W_\nu-W_\mu)Cr .
\]
In view of \eqref{e:bandloc} and \eqref{e:phaseerror} this gives $\dist(\alpha,E_\nu)^m\lesssim_\Omega T^{-6}$. Interchanging $\mu$ and $\nu$ proves \eqref{e:bandwidth}.
\end{proof}

For a simple limiting eigenvalue the sum over the other crests in \eqref{e:bandimages} determines the leading phase dependence explicitly.

\begin{corollary}[A simple limiting eigenvalue]\label{c:shape}
Suppose $m=1$ in \namedref{Theorem}{t:bands}. Let $(r_*,w_*)$ be an eigenvector at $\alpha_*$ and put
\[
 \mathcal I=\int_\R X_*'(y)w_*(y)\dD y,\qquad
 \mathcal N=2\int_\R r_*(-y)w_*(y)\dD y .
\]
These integrals converge absolutely and $\mathcal N\ne0$. Denote the unique point in $E_\mu$ by $\alpha_\mu$. Uniformly for $0\le\mu,\nu\le1$,
\begin{equation}\label{e:bandshape}
 \alpha_\mu-\alpha_\nu
 =\frac{\delta^2\mathcal I^2}{2\pi\mathcal N}
     \big[\mu(1-\mu)-\nu(1-\nu)\big]+o(\delta^2).
\end{equation}
The formula extends periodically in each exponent. For a complex eigenvector the numerator contains the ordinary complex square $\mathcal I^2$. The coefficient is invariant under rescaling and may vanish.
\end{corollary}

\begin{proof}
Apply the projections in \namedref{Proposition}{p:proj} to $(r_*,w_*)$ restricted to $I_T$. The resulting eigenvectors $(r_\mu,w_\mu)$ converge in $L^2$ after extension by zero, uniformly in $\mu$, and satisfy the upper bound in \eqref{e:bandloc}. Its analogue on the line and $X_*'(y)\lesssim(1+|y|)^2$ give absolute convergence of both integrals by Cauchy--Schwarz.

Reflection followed by complex conjugation preserves each Floquet space. This operation commutes with $\widetilde{\ds}$ and $C$ by the oddness of $X_\delta$ and evenness of $C$, and reverses $\p_y$. It follows by integration by parts and the self-adjointness of $\widetilde{\ds}$ that
\[
 L_\nu(y)=\big(\overline{w_\nu(-y)},\overline{r_\nu(-y)}\big)
\]
is an adjoint eigenvector at $\overline{\alpha_\nu}$. The same argument applies on the line. The pairing of the line adjoint eigenvector with $(r_*,w_*)$ equals $\mathcal N$. It cannot vanish since the ranges of a rank-one Riesz projection and its adjoint are in nondegenerate duality.

To compare the two eigenvalues we need a vector in the domain for the exponent $\nu$. Evaluating all transport resolvents at $\alpha_\mu$, we take $(-W_\nu Cr_\mu,-S_\nu Cr_\mu)$. The first row of $\alpha_\mu-\mathcal A_{\delta,\nu}$ annihilates this vector. The second gives $-C(r_\mu+W_\nu Cr_\mu)=-C(W_\nu-W_\mu)Cr_\mu$. Pairing with $L_\nu$ we obtain
\begin{equation}\label{e:bandpair}
\begin{aligned}
 &(\alpha_\mu-\alpha_\nu)\ip{L_\nu}{(-W_\nu Cr_\mu,-S_\nu Cr_\mu)}\\
 &\qquad=-\int_{I_T}r_\nu(-y)C(y)\big[(W_\nu-W_\mu)Cr_\mu\big](y)\dD y .
\end{aligned}
\end{equation}
The inner product on the left tends uniformly to $\mathcal N$ by \namedref{Lemma}{l:compact} and the uniform convergence $\alpha_\mu\to\alpha_*$.

For each fixed $n\ne0$, the shift $z\mapsto z+nT$ adds $2\pi n/\delta$ to $X_\delta(z)$ and leaves its derivative unchanged. Thus \eqref{e:cutlift} gives, locally uniformly in $y,z$ and uniformly in $\mu$,
\begin{align*}
 &\delta^{-2} K_\delta(y,z+nT;\alpha_\mu)\\
 &\qquad\longrightarrow
 -\frac1{4\pi^3 n^2}
 \int_0^\infty \mathrm{e}^{-\alpha_*s}X_*'(y+s)\dD s
 \int_0^\infty \mathrm{e}^{-\alpha_*t}X_*'(z-t)\dD t .
\end{align*}
Indeed, for bounded $y,z$ we have $h=|y-z-nT|$ lies between positive constant multiples of $|n|T$ and the discarded terms are exponentially small in $h$. On the support of the cutoffs, $\delta^2$ times the squared denominator in \eqref{e:cutlift} is bounded below by a positive multiple of $n^2$, by the interval estimate above and the uniform upper and positive lower bounds on $\delta T^3$. Exponential decay in $s,t$ absorbs the polynomial growth of the numerator. This also justifies summation over $n\ne0$ by the resulting $O(n^{-2})$ bound.

To pass to the limit in \eqref{e:bandpair}, note that $d_y^2 C(y)r_\mu(y)$ has a uniformly bounded $L^1$ norm and uniformly small $L^1$ tails by \eqref{e:bandloc}. Together with \eqref{e:imagedifference} this controls the part where at least one variable lies in $[-T/4,T/4]$. Where both variables lie outside this interval, each factor $Cr$ has $L^2$ norm $O(T^{-4})$. The contribution to the unscaled pairing is then $O(T^{-8})=o(\delta^2)$ by the unweighted bounds for $W_\nu,W_\mu$. On fixed bounded intervals we use the $L^2$ convergence of the eigenvectors.

Finally, $w_*=-(\alpha_*-\p_y)^{-1} C_*r_*$ and Fubini's theorem give
\[
 \int_\R C_*(z)r_*(z)
 \int_0^\infty \mathrm{e}^{-\alpha_*t}X_*'(z-t)\dD t\dD z
 =-\int_\R X_*'(y)w_*(y)\dD y=-\mathcal I .
\]
The factor obtained by integrating in $y$ has the same value by reflection, since $X_*'$ and $C_*$ are even. The right-hand side of \eqref{e:bandpair} divided by $\delta^2$ is consequently
\[
 \frac{\mathcal I^2}{4\pi^3}
 \sum_{n\ne0}\frac{\mathrm{e}^{2\pi\ii n\nu}-\mathrm{e}^{2\pi\ii n\mu}}{n^2}+o(1).
\]
We now use the Fourier series of the second Bernoulli polynomial \cite{nist},
\[
 \sum_{n\ne0}\frac{\mathrm{e}^{2\pi\ii nt}}{n^2}
 =2\pi^2\bigl(\tfrac16-t(1-t)\bigr),\qquad 0\le t\le1 .
\]
Subtracting its values at $\nu$ and $\mu$ gives \eqref{e:bandshape}.
\end{proof}

We return to the question of the fastest growing disturbance. Suppose that the limiting spectrum has a unique point of maximal real part, that this point is real and algebraically simple, and that $\mathcal I\ne0$. By \eqref{e:count} its continuation has the largest real part for every exponent once the wave is sufficiently close to the extreme wave. Choosing a real limiting eigenvector and taking $\nu=0$ in \eqref{e:bandshape}, we find
\begin{equation}\label{e:selection}
 \Gamma_\mu-\Gamma_0=
 \frac{\mathcal I^2}{18\pi c_*^2\mathcal N}\,
 q_0^5\mu(1-\mu)+o(q_0^5),\qquad 0\le\mu\le1 .
\end{equation}
Indeed $\delta^2/q_0=q_0^5/(9c^2)$ and $c\to c_*$. The remainder is uniform, so every maximizing exponent tends to $1/2$ when $\mathcal N>0$ and to $0$ modulo one when $\mathcal N<0$. In each case the limiting quadratic function has a unique maximizer on the circle. Thus infinitely many exchanges of dominance between the two endpoints accumulating at the extreme wave, as conjectured in \cite{pnas,jfm}, would require at least one of the above hypotheses to fail. The expansion leaves open the exact location of the maximum at a finite wave.

\section{Numerical method and results}\label{sec:num}

Close to the extreme wave, even a small error in $s_{\rm lim}$ can appreciably change the exponent inferred from \eqref{e:main}. We avoid this difficulty by comparing the steepnesses of two waves with relative crest speeds $q_0$ and $q_0/2$. The comparison requires no prior estimate of $s_{\rm lim}$ or $\kappa_*$. To measure the effect of the Floquet exponent we instead compare growth rates on the same wave, repeating the computation on several grids to see how well the small differences are resolved.

\subsection{Numerical method}\label{sec:method}

The rapid change of inclination near the crest takes place over a conformal distance of order $q_0^3$. Lushnikov, Dyachenko and Silantyev \cite{map} used an arctangent map to concentrate grid points near the crest. We use an elliptic map for this purpose. We compute the wave and, after removing the Floquet factor, its spectrum on a common grid of $2N+1$ equally spaced nodes in the new coordinate $\tau$ on $[-\pi,\pi)$.

\paragraph{The Dirichlet--Neumann operator on the refined grid.}
For the Jacobi amplitude map of Dyachenko, Hur and Silantyev \cite{almost}, we choose the complementary modulus in terms of the crest speed. Set $\alpha_e=q_0^3/4$, $m_e=1-\alpha_\mathrm{e}^2$ and $K=K(m_e)$, where $K(m)=\int_0^{\pi/2}(1-m\sin^2 z)^{-1/2}\dD z$. For $-\pi<\tau<\pi$ put $x=K\tau/\pi$, $H=\pi K(\alpha_\mathrm{e}^2)/K$, and use Jacobi functions of parameter $m_e$. The real quarter-period shift \cite{nist} puts the map in the form
\[
 \tan(u/2)=\alpha_e\,\frac{\operatorname{sn}x}{\operatorname{cn}x},
 \qquad u_\tau=\frac{2K\alpha_e}{\pi\operatorname{dn}x},
 \qquad \mathcal K=u_\tau\ds .
\]
The pullback of $\mathcal K$ acts diagonally in the real trigonometric basis,
\begin{equation}\label{e:ell-mult}
 \mathcal K\cos(j\tau)=j\tanh(jH)\cos(j\tau),\qquad
 \mathcal K\sin(j\tau)=j\coth(jH)\sin(j\tau).
\end{equation}
Here $j$ runs over the positive integers for periodic data and the positive half-integers for antiperiodic data, and $\mathcal K1=0$.

To see this, extend
$\omega=(\operatorname{cn}x-\ii\alpha_e\operatorname{sn}x)/
(\operatorname{cn}x+\ii\alpha_e\operatorname{sn}x)$
to $-H<\Imm\tau<0$. The product of numerator and denominator is $\operatorname{dn}^2x$, which has no zeros or poles in this open strip \cite{nist}. The top trace is $\mathrm{e}^{-\ii u}$. The imaginary quarter-period identities in \cite{nist} give the bottom trace
\[
 \omega(\tau-\ii H)=
 \frac{\operatorname{dn}x-\alpha_e}{\operatorname{dn}x+\alpha_e},
 \qquad x=K\tau/\pi,\quad \tau\in\R.
\]
The apparent singularity over $\tau=0$ on this boundary is removable. Periodicity and the maximum principle give $|\omega|<1$ inside. Pull the lower half-plane harmonic extension back by $\ii\log\omega$, with top trace $u(\tau)$. On the open bottom edge $-\pi<\tau<\pi$ this map takes values on the imaginary axis. By symmetry the bottom condition is Neumann for even data and Dirichlet for odd data. At the two bottom corners the map approaches infinite depth and the extension remains bounded. Separation of variables gives \cref{e:ell-mult}, since the top normal derivative acquires the factor $u_\tau$.

\paragraph{Computation of the wave.}

To keep the small height differences near the crest in the unknown itself, we solve for $h=Y(0)-Y$ and $Y(0)$ with $h(0)=0$. Multiplying \eqref{e:babenko} by $-u_\tau$ and using $c^2=q_0^2+2Y(0)$ gives
\[
 (q_0^2+h)\mathcal K h+u_\tau(Y(0)-h)+\half\mathcal K(h^2)=0 .
\]
We continue from $q_0=0.94$, solving this equation by Newton iteration at the nodes. Evenness leaves $N$ noncentral samples of $h$ and the crest elevation to be determined. For the steepness test we refine this solution by a second Newton iteration using the original Bernoulli condition
\[
 X_\tau^2+h_\tau^2=\frac{c^2u_\tau^2}{q_0^2+2h},\qquad X_\tau=u_\tau-\mathcal K h .
\]
For this iteration we divide the residual and the corresponding row of the Jacobian by $2X_\tau$ to reduce the effect of cancellation near the crest. In both solves we stop when the largest correction falls below $2\times10^{-16}$. The cosine interpolant at $\tau=\pi$ gives $h(\pi)=2\pi s$.

\paragraph{Computation of the spectrum.}

In the refined coordinate $u_\tau mr=X_\tau\zeta$ is the first component of the discretization. Multiplication of the first equation in \eqref{e:spec} by $u_\tau$ and the second by $b$ gives the periodic problem
\begin{equation}\label{e:ell-base}
 \lambda\begin{pmatrix}u_\tau mr\\ w\end{pmatrix}
 =L_0\begin{pmatrix}u_\tau mr\\ w\end{pmatrix},\qquad
 L_0=\begin{pmatrix}\p_\tau\circ(b/u_\tau)&\mathcal K\\-b^2V/u_\tau&(b/u_\tau)\p_\tau\end{pmatrix}.
\end{equation}
For the first entry we multiply by $b/u_\tau$ before differentiating. Removing the Floquet factor $\mathrm{e}^{\ii\mu u}$ from both components shifts the symbol of $\ds$. The constant Fourier mode needs separate treatment, as in \cite{bmv}. Since $|k+\mu|-|k|=\mu(\sgn k+\one_{\{k=0\}})$ for $k\in\Z$ and $0\le\mu\le1$, the corresponding periodic operator is
\begin{equation}\label{e:densepencil}
 L_\mu=L_0+\mu
 \begin{pmatrix}
  \ii b & u_\tau(-\ii\HH+P_0)\\
  0 & \ii b
 \end{pmatrix},\qquad
 P_0 f=\frac1{2\pi}\int_{-\pi}^{\pi}f(\tau)u_\tau(\tau)\dD\tau .
\end{equation}
Here $\HH=\p_u\ds_{\rm per}^{-1}$ has symbol $\ii\sgn k$. As $\p_\tau\HH=-\mathcal K$, we compute $-\HH f$ by integrating $\mathcal K f$ in $\tau$ and fixing the constant by the condition of zero $u$-mean. We also solve the endpoint problems directly using \eqref{e:ell-mult}. The antiperiodic check uses $2N$ nodes and half-integer frequencies.

\subsection{The change of steepness}\label{sub:steepnum}
Consider two computed waves with relative crest speeds $q_0$ and $q_0/2$. Denote the squared speed at the trough by $T(q_0)=q(\pi)^2$. The identity $4\pi s(q_0)=T(q_0)-q_0^2$ separates the contributions of the two ends of the profile. If $\Delta s(q_0)=s(q_0/2)-s(q_0)$, then
\begin{equation}\label{e:dyadic-test}
 R(q_0)=\frac{16\pi\Delta s(q_0)}{3q_0^2}=1+\frac{4q_0}{3}E(q_0),\qquad
 E(q_0)=\frac{T(q_0/2)-T(q_0)}{q_0^3}.
\end{equation}
By \namedref{Proposition}{p:height}, $R(q_0)$ tends to one. The behavior of $E$ is of independent interest. If $|E|\le M$ along an entire sequence obtained by successively halving $q_0$, summation of the trough differences gives
\[
 \left|4\pi(s_{\rm lim}-s(q_0))-q_0^2\right|
 \le\sum_{i\ge0} M(q_0/2^i)^3=\tfrac87 M q_0^3 .
\]
Thus boundedness of $E$ would give a cubic remainder along such a sequence. This argument uses only the convergence of the selected waves to the extreme wave.

\begin{figure}[htbp]
\centering
\includegraphics[width=150mm]{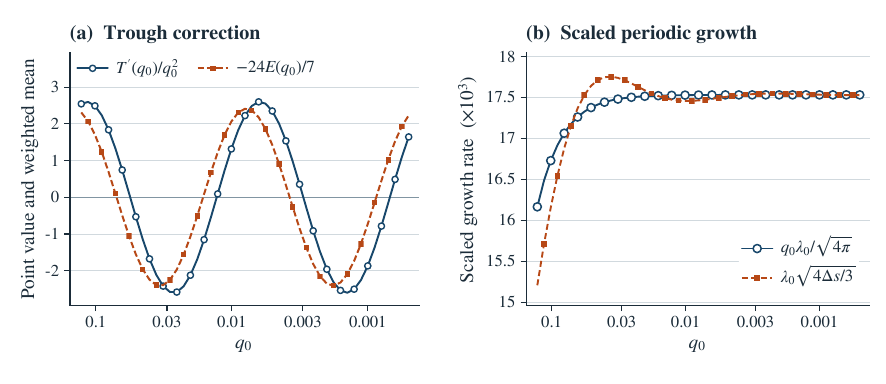}
\caption{Halving pairs in order of decreasing relative crest speed. (a) The scaled trough derivative and the weighted mean computed from two trough values. (b) The selected periodic growth rate in two normalizations, one from the speed and the other from the steepness increment. Lines connect the 49 pairs at $N=320$. Symbols are staggered for visibility.}
\label{fig:steepnum}
\end{figure}

We computed 55 waves with $q_0=0.128\,2^{-j/6}$, $0\le j\le54$, giving 49 halving pairs at each of $N=224,272,320$. The relative Bernoulli defect on $4N+1$ points was below $1.5\times10^{-10}$. We also differentiated the two steady equations in \cref{sec:method} with the coordinate map held fixed, using $c\,\p_{q_0} c-\p_{q_0}Y(0)=q_0$. The two values of $T'(q_0)/q_0^2$ agreed within $8.4\times10^{-13}$. Along a smooth segment the mean of $T'(t)/t^2$ over $q_0/2<t<q_0$ with weight $t^2$ is exactly $-24E(q_0)/7$. Thus \cref{fig:steepnum}(a) compares a derivative at the endpoint with its average over the interval. The sign of $E$ changes repeatedly and $|E|<0.704$ on the sampled pairs. Boundedness all the way to the limit does not follow from these data.

\begin{table}[htbp]
\centering\small
\caption{Halving test at $N=320$. Here $\Delta s=\Delta s(q_0)$ and $\lambda_0$ is the selected fast periodic eigenvalue of the wave at $q_0$. Each difference uses the second wave at $q_0/2$.}\label{tab:steepnum}
\begin{tabular}{@{}rrrrrr@{}}
\toprule
$q_0$ & $R(q_0)$ & $E(q_0)$ & $T'(q_0)/q_0^2$ & $q_0\lambda_0$ & $\lambda_0\sqrt{4\Delta s/3}$\\
\midrule
0.128  & 0.885078 & $-0.67337$ & $+2.54342$ & 0.05730096 & 0.01520715\\
0.064  & 1.012263 & $+0.14370$ & $+0.74212$ & 0.06118439 & 0.01736530\\
0.032  & 1.029801 & $+0.69846$ & $-2.42064$ & 0.06195943 & 0.01773696\\
0.016  & 0.999478 & $-0.02447$ & $-1.15535$ & 0.06210653 & 0.01751535\\
0.008  & 0.992505 & $-0.70263$ & $+2.22342$ & 0.06213429 & 0.01746195\\
0.004  & 0.999491 & $-0.09546$ & $+1.53487$ & 0.06213952 & 0.01752477\\
0.002  & 1.001830 & $+0.68634$ & $-1.96144$ & 0.06214051 & 0.01754555\\
0.001  & 1.000283 & $+0.21261$ & $-1.86966$ & 0.06214069 & 0.01753205\\
0.0005 & 0.999567 & $-0.65005$ & $+1.64232$ & 0.06214073 & 0.01752578\\
\bottomrule
\end{tabular}
\end{table}

To compare the two normalizations in \cref{t:main}, we computed the periodic eigenvalue $\lambda_0$ nearest $0.061/q_0$ by shift-invert iteration. The residual of a unit eigenvector was below $6.0\times10^{-10}$. The largest mesh spreads in $R$, $E$ and $q_0\lambda_0$ were below $9.1\times10^{-11}$, $1.4\times10^{-7}$ and $2.3\times10^{-12}$, respectively. At $q_0=0.00025$ we obtained $s\simeq0.1410634790066471$ and $q_0\lambda_0\simeq0.062140735$. The final column of \cref{tab:steepnum} replaces $s_{\rm lim}-s(q_0)$ by the estimate $4\Delta s/3$. Its ratio to $q_0\lambda_0/\sqrt{4\pi}$ equals $\sqrt{R(q_0)}$ identically. By \eqref{e:dyadic-test} the two curves in \cref{fig:steepnum}(b) therefore show how the variation of the trough speed affects the measured rate. To decide whether the selected eigenvalue gives the largest growth we must also examine the rest of the spectrum.

\subsection{Crest curvature and the inner angle}\label{sub:innernum}

We tested \namedref{Proposition}{p:unique} on every sixth wave in the continuation of \cref{sub:steepnum}. Write $\Theta_{q_0}(x)=\theta(\delta x)$, where $\delta=q_0^3/(3c)$. At the crest the physical radius of curvature satisfies
\[
 R_c=\frac{X_\tau(0)^2}{h_{\tau\tau}(0)},\qquad
 C(q_0):=\frac{R_c}{q_0^2}=\frac{1}{3\Theta_{q_0}'(0)}.
\]
Indeed, $h_\tau(0)=0$, $q_0X_\tau(0)=c u_\tau(0)$ and $\Theta_{q_0}'(0)=\delta h_{\tau\tau}(0)/(u_\tau(0)X_\tau(0))$. We differentiated the cosine interpolant of $h$ twice at zero and evaluated $\arctan(h_\tau/X_\tau)$ at the inverse images of $u=\delta j/20$, $0\le j\le800$. The last column of \cref{tab:innernum} gives
\[
 \max_{0\le j\le800}|\Theta_{q_0}(j/20)-\Theta_{q_0/2}(j/20)|.
\]
This sampled maximum was unchanged on retaining only even $j$. Across all three resolutions, the largest spread at a fixed sample was $7.4\times10^{-11}$ radians or less, and the relative Bernoulli defect there was below $1.1\times10^{-10}$.

\begin{table}[htbp]
\centering\small
\caption{Inner angle and crest curvature. Differences use $N=320$. The spread is the range of $C(q_0)$ over $N=224,272,320$.}\label{tab:innernum}
\begin{tabular}{@{}rrrrr@{}}
\toprule
$q_0$ & $C(q_0)$ & Spread & $|C(q_0)-C(q_0/2)|$ & Angle difference (rad)\\
\midrule
0.128   & 2.5907101 & $1.76\times10^{-12}$ & $1.18\times10^{-2}$ & $8.98\times10^{-3}$\\
0.032   & 2.5767486 & $7.40\times10^{-12}$ & $4.15\times10^{-4}$ & $3.20\times10^{-4}$\\
0.008   & 2.5762554 & $9.91\times10^{-11}$ & $1.47\times10^{-5}$ & $1.13\times10^{-5}$\\
0.002   & 2.5762379 & $5.28\times10^{-10}$ & $5.23\times10^{-7}$ & $4.03\times10^{-7}$\\
0.001   & 2.5762374 & $4.44\times10^{-10}$ & $9.20\times10^{-8}$ & $7.59\times10^{-8}$\\
0.0005  & 2.5762373 & $7.68\times10^{-9}$ & $5.21\times10^{-9}$ & $1.43\times10^{-8}$\\
0.00025 & 2.5762373 & $2.68\times10^{-8}$ & --- & ---\\
\bottomrule
\end{tabular}
\end{table}

The values in \cref{tab:innernum} suggest $C(q_0)\to2.57624$, or $\Theta'(0)\simeq0.129388$. The final curvature difference is smaller than the mesh spread at either endpoint. We therefore draw no conclusion on its decay rate from this pair.

\subsection{The largest growth rate over the sampled spectra}\label{sub:dense}

A calculation near one selected eigenvalue can miss a faster instability. We therefore computed all eigenvalues of each complex matrix in \eqref{e:densepencil}, of dimension $4N+2$, at $\mu=j/16$ for $0\le j\le8$, with $N=144,192$. We imposed no cutoff on the imaginary part. Complex conjugation covers the other half of the Floquet interval. Denote by $G_N(\mu)$ the largest computed real part multiplied by $q_0$. We also diagonalized the periodic and antiperiodic matrices directly, using a half-integer basis in the latter case.

\begin{table}[htbp]
\centering\small
\caption{Sampled scaled spectral bounds. The maximum and range are taken over nine values of $G_{192}(\mu)$. The last column gives $\max_\mu|G_{192}(\mu)-G_{144}(\mu)|$ on that grid. Ranges below $10^{-12}$ are grouped together because roundoff and grid effects can mask phase dependence.}\label{tab:dense}
\begin{tabular}{@{}rrrr@{}}
\toprule
$q_0$ & Maximum & Range & Mesh difference\\
\midrule
$0.128$   & $0.057300964$ & $2.07\times10^{-4}$ & $3.4\times10^{-14}$\\
$0.064$   & $0.061184584$ & $2.50\times10^{-7}$ & $2.2\times10^{-14}$\\
$0.032$   & $0.061959427$ & $2.09\times10^{-8}$ & $2.2\times10^{-14}$\\
$0.016$   & $0.062106529$ & $5.05\times10^{-10}$ & $2.7\times10^{-14}$\\
$0.008$   & $0.062134290$ & $8.29\times10^{-12}$ & $4.9\times10^{-14}$\\
$0.004$   & $0.062139522$ & $<10^{-12}$ & $4.7\times10^{-14}$\\
$0.002$   & $0.062140508$ & $<10^{-12}$ & $4.5\times10^{-14}$\\
$0.001$   & $0.062140693$ & $<10^{-12}$ & $2.9\times10^{-14}$\\
$0.0005$  & $0.062140728$ & $<10^{-12}$ & $1.6\times10^{-13}$\\
$0.00025$ & $0.062140735$ & $<10^{-12}$ & $3.9\times10^{-12}$\\
\bottomrule
\end{tabular}
\end{table}

Over the 180 matrices in \cref{tab:dense}, the Euclidean residual for a unit leading eigenvector, multiplied by $q_0$, was below $5.7\times10^{-14}$. The largest discrepancy in scaled growth from the direct endpoint solves was below $2.4\times10^{-13}$. At $\mu=0$ the discrepancy from the targeted $N=320$ root of \cref{sub:steepnum} was below $3.8\times10^{-12}$. The oversampled relative Bernoulli defects were below $5.1\times10^{-8}$ and $7.0\times10^{-11}$ at the two respective orders.

Some other eigenvalues were sensitive to the mesh. For instance, at $q_0=0.064$ and $\mu=0$, the second largest real part was $0.2745$ at $N=144$ (absolute imaginary part about $935$) and $9.7\times10^{-5}$ at $N=192$, while the leading real part was $0.9560061$ at both orders. We retained all eigenvalues when taking the maximum. These comparisons provide no error enclosure for the infinite-dimensional problem or for unsampled phases. At the smallest $q_0$, the sampled maximum suggests $\kappa_*\simeq0.0621407$, corresponding to $\kappa_*/\sqrt{4\pi}\simeq0.0175296$ in the steepness normalization.

\begin{figure}[htbp]
\centering
\includegraphics[width=150mm]{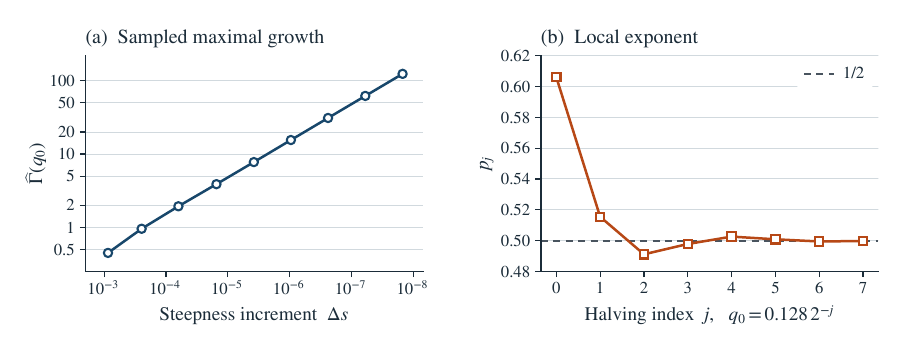}
\caption{Growth as the height approaches its limit. (a) The largest real part over the sampled spectra versus the steepness increment, with both axes logarithmic and the increment decreasing to the right. (b) Adjacent logarithmic slopes, with the sign chosen for a positive blow-up exponent. The dashed line marks the theoretical limit.}
\label{fig:rate}
\end{figure}

We can now test the exponent in \eqref{e:main} directly. Write $\widehat\Gamma(q_0)=\max_\mu G_{192}(\mu)/q_0$ for the largest growth rate on the sampled grid. For $q_0=0.128\,2^{-j}$ we computed the adjacent logarithmic slopes
\[
 p_j=\frac{\log(\widehat\Gamma(q_0/2)/\widehat\Gamma(q_0))}
 {\log(\Delta s(q_0)/\Delta s(q_0/2))},\qquad 0\le j\le7 ,
\]
using $\Delta s$ at $N=320$. For the continuum rates at any fixed nonempty set of phases, the ratios in the numerator and denominator tend to $2$ and $4$, respectively, by \cref{t:main} and \eqref{e:steep}. This predicts a limit of $1/2$. As shown in \cref{fig:rate}, the last three measured exponents were $0.500856$, $0.499445$ and $0.499742$. No limiting height, fitted intercept or growth prefactor enters this calculation.

\subsection{Ordered growth rates and counts above a threshold}\label{sub:ranknum}

To examine the convergence $q_0\Gamma_{\mu,j}\to\kappa_j$ in \cref{t:rank}, we diagonalized \eqref{e:densepencil} at three orders $N=192,240,288$ and five phases $\mu=k/8$, $0\le k\le4$, for each of six crest speeds. We sorted all scaled eigenvalues $\alpha=q_0\lambda$ by decreasing real part, retaining algebraic multiplicities. For each matrix we also counted the eigenvalues with $\Res\alpha>h$ for $h=0.03,0.01,0.002$, in that order.

\begin{table}[htbp]
\centering\footnotesize
\setlength{\tabcolsep}{2.6pt}\renewcommand{\arraystretch}{1.18}
\caption{Ranges of the three largest scaled real parts over fifteen spectra per wave. A single value means that both endpoints round to the same number. Each count triple holds at all five sampled phases for the indicated order.}\label{tab:ranknum}
\begin{tabular}{@{}rccc ccc@{}}
\toprule
& \multicolumn{3}{c}{Scaled real part by rank} & \multicolumn{3}{c}{Counts by order}\\
\cmidrule(lr){2-4}\cmidrule(l){5-7}
$q_0$ & $j=1$ & $j=2$ & $j=3$ & $N=192$ & $N=240$ & $N=288$\\
\midrule
$0.008$   & $0.062134290$ & $0.014264532$--$0.014264539$ & $0.002918134$--$0.005597583$ & $(1,2,5)$ & $(1,2,3)$ & $(1,2,3)$\\
$0.004$   & $0.062139522$ & $0.014305792$--$0.017735475$ & $0.003229454$--$0.017735381$ & $(1,2,3)$ & $(1,4,5)$ & $(1,2,3)$\\
$0.002$   & $0.062140508$ & $0.014313580$ & $0.003290063$--$0.005853706$ & $(1,2,5)$ & $(1,2,5)$ & $(1,2,3)$\\
$0.001$   & $0.062140693$ & $0.014315048$--$0.017821615$ & $0.003301599$--$0.017821606$ & $(1,2,3)$ & $(1,2,3)$ & $(1,4,5)$\\
$0.0005$  & $0.062140728$ & $0.014315324$ & $0.003303777$--$0.005453700$ & $(1,2,3)$ & $(1,2,3)$ & $(1,2,5)$\\
$0.00025$ & $0.062140735$ & $0.014315376$ & $0.003304187$ & $(1,2,3)$ & $(1,2,3)$ & $(1,2,3)$\\
\bottomrule
\end{tabular}
\end{table}

Across \cref{tab:ranknum}, the largest ranges over phases at fixed $(q_0,N)$ were $8.32\times10^{-12}$, $9.34\times10^{-8}$ and $3.33\times10^{-6}$ for ranks one to three. The corresponding largest ranges over orders at fixed $(q_0,\mu)$ were $7.46\times10^{-14}$, $3.51\times10^{-3}$ and $1.45\times10^{-2}$. Thus close agreement across phases can coexist with substantial mesh sensitivity. For instance, at $q_0=0.001$ and $N=288$ two modes with $\Res\alpha\simeq0.01782$ and $|\Imm\alpha|\simeq37.45$ occupy ranks two and three. The count above $0.01$ rises from two on both coarser grids to four on the finest grid. We retained both modes in the table.

Only at $q_0=0.00025$ do all three counts agree across all orders. There the range of each of the first three real parts over all fifteen spectra is below $7\times10^{-14}$. This agreement gives no error bound for $\kappa_j$ and does not establish that the chosen thresholds avoid all limiting spectral real parts, as required for the count conclusion of \cref{t:rank}.

To compare these growth rates with earlier computations we first consider Longuet-Higgins and Tanaka \cite{lt}. Their estimate $q_0\lambda_1\simeq0.0621$ concerns the first deep-water instability. In their graph of $(\epsilon\lambda_1)^2$ the fitted intercept is $0.0019305$ with $\epsilon=q_0/\sqrt2$. Thus the implied value of $q_0\lambda_1$ and the relative difference from the last entry of \cref{tab:dense} are
\[
 \sqrt{2(0.0019305)}\simeq0.06213695,\qquad
 \left|\frac{0.062140735}{\sqrt{2(0.0019305)}}-1\right|\simeq0.0061\%.
\]
Their second-mode estimate $q_0\lambda_2\simeq0.016$ can be compared with the second entry by rank, about $0.01432$, in the last row of \cref{tab:ranknum}. Such comparisons involve a fitted value or a tracked mode on one side and finite-wave ordered spectra on the other. Agreement of the values alone cannot identify the modes by continuation.

By \namedref{Corollary}{c:radius} the time scale $q_{0,\rm phys}/g$ is also asymptotically proportional to $\sqrt{R_{c,\rm phys}/g}$. The revised isolated-crest calculation \cite{ld} gives $\sqrt2(0.0434)\simeq0.06138$ in the same speed normalization. Combining the smallest-speed entries in Tables~\ref{tab:innernum} and~\ref{tab:dense} gives $\widehat\Gamma\sqrt{R_c}\simeq0.09974$. The earlier isolated-crest calculation \cite{lc} reported $0.123$ in this curvature normalization and was subsequently revised in \cite{ld}.

\subsection[The difference between periodic and antiperiodic growth rates]
  {The difference between periodic and\\antiperiodic growth rates}\label{sub:phasenum}
The comparison of the two waves in the introduction showed a reversal in the order of the periodic and antiperiodic growth rates. We finally examine how well the phase dependence is resolved as these rates approach each other. Under the hypotheses of \eqref{e:selection}, division by the difference of the endpoint values eliminates the unknown coefficient. Thus
\[
 \frac{\Gamma_0-\Gamma_\mu}{\Gamma_0-\Gamma_{1/2}}\longrightarrow 4\mu(1-\mu)
 \quad (0\le\mu\le1),\qquad
 \frac{\Gamma_0-\Gamma_{1/2}}{q_0^5}\longrightarrow -\frac{\mathcal I^2}{72\pi c_*^2\mathcal N}.
\]
For $q_0\Gamma_\mu$ we used $G_N(\mu)$ from \cref{sub:dense}. Let $D_N=G_N(0)-G_N(1/2)$ and let $F_N$ be the maximum absolute difference of the first ratio from $4\mu(1-\mu)$ on the nine sampled phases.

\begin{table}[htbp]
\centering\small
\caption{Phase differences for the leading computed real part. The sign of $D_N$ refers to the periodic value minus the antiperiodic value. The last row illustrates loss of resolution.}\label{tab:shape}
\begin{tabular}{@{}rrrrrr@{}}
\toprule
$q_0$ & $D_{192}$ & $D_{144}/q_0^6$ & $D_{192}/q_0^6$ & $F_{144}$ & $F_{192}$\\
\midrule
$0.128$ & $ 2.068\times10^{-4}$  & $47.01$ & $47.01$ & $0.272$ & $0.272$\\
$0.064$ & $-1.959\times10^{-7}$  & $-2.85$ & $-2.85$ & $0.723$ & $0.723$\\
$0.032$ & $ 2.087\times10^{-8}$  & $19.43$ & $19.43$ & $0.000666$ & $0.000667$\\
$0.016$ & $ 5.051\times10^{-10}$ & $30.10$ & $30.11$ & $0.00471$ & $0.00474$\\
$0.008$ & $ 8.294\times10^{-12}$ & $31.63$ & $31.64$ & $0.00186$ & $0.00351$\\
$0.004$ & $ 1.292\times10^{-13}$ & $31.73$ & $31.55$ & $0.379$ & $0.215$\\
\bottomrule
\end{tabular}
\end{table}

At $q_0=0.064$ the endpoint difference changes sign relative to the neighboring rows, and the normalized shape differs substantially from the prediction. At $0.032$, $0.016$ and $0.008$ the two grids give $F_N<0.005$. At $0.004$ the mesh discrepancy in \cref{tab:dense} is already a substantial fraction of $|D_{192}|$. At smaller speeds it is comparable to or larger than the endpoint difference. We report the raw differences in the archive and draw no inference from those ratios. Thus the three intermediate waves give a close approximation to the predicted parabola. Whether the limiting spectral bound is a simple real eigenvalue with $\mathcal I\ne0$ remains open.

The computations also illustrate a limitation of the count in \cref{t:rank}. Its threshold is fixed in the rescaled variable. Although \eqref{e:linecount} ensures that infinitely many positive real eigenvalues accumulate at zero, their asymptotic density is unknown. A separate question is the rate at which the centers of the spectral clusters approach their limiting positions. The comparison of phases on a single wave eliminates precisely this common displacement.

\phantomsection
\section*{Acknowledgments}
\addcontentsline{toc}{section}{Acknowledgments}
\noindent
Yang was supported by the National Natural Science Foundation of China
(Grant No.~12561101).

\begingroup
\phantomsection

\endgroup


\begin{thebibliography}{99}
\addcontentsline{toc}{section}{References}
\setlength{\emergencystretch}{2em}
\interlinepenalty=10000

\bibitem{amick}
Amick C~J. Bounds for water waves. Archive for Rational Mechanics and Analysis, 1987, 99(2): 91-114.

\bibitem{aft}
Amick C~J, Fraenkel L~E, Toland J~F. On the Stokes conjecture for the wave of extreme form. Acta Mathematica, 1982, 148(1): 193-214.

\bibitem{banner}
Banner M~L, Barthelemy X, Fedele F, Allis M, Benetazzo A, Dias F, Peirson W~L. Linking reduced breaking crest speeds to unsteady nonlinear water wave group behavior. Physical Review Letters, 2014, 112(11): 114502.

\bibitem{berti}
Berti M. Long time dynamics of space periodic water waves//Proceedings of the International Congress of Mathematicians 2026, SIAM, 2026, 5: 213-233.

\bibitem{bfm}
Berti M, Franzoi L, Maspero A. Traveling quasi-periodic water waves with constant vorticity. Archive for Rational Mechanics and Analysis, 2021, 240(1): 99-202.

\bibitem{bmv}
Berti M, Maspero A, Ventura P. Full description of Benjamin--Feir instability of Stokes waves in deep water. Inventiones Mathematicae, 2022, 230(2): 651-711.

\bibitem{bmvfd}
Berti M, Maspero A, Ventura P. Benjamin--Feir instability of Stokes waves in finite depth. Archive for Rational Mechanics and Analysis, 2023, 247(5): 91.

\bibitem{bdtreg}
Buffoni B, Dancer E~N, Toland J~F. The regularity and local bifurcation of steady periodic water waves. Archive for Rational Mechanics and Analysis, 2000, 152(3): 207-240.

\bibitem{bdt}
Buffoni B, Dancer E~N, Toland J~F. The sub-harmonic bifurcation of Stokes waves. Archive for Rational Mechanics and Analysis, 2000, 152(3): 241-271.

\bibitem{cv}
Constantin A, Varvaruca E. Steady periodic water waves with constant vorticity: regularity and local bifurcation. Archive for Rational Mechanics and Analysis, 2011, 199(1): 33-67.

\bibitem{pnas}
Deconinck B, Dyachenko S~A, Lushnikov P~M, Semenova A. The dominant instability of near-extreme Stokes waves. Proceedings of the National Academy of Sciences of the United States of America, 2023, 120(32): e2308935120.

\bibitem{jfm}
Deconinck B, Dyachenko S~A, Semenova A. Self-similarity and recurrence in stability spectra of near-extreme Stokes waves. Journal of Fluid Mechanics, 2024, 995: A2.

\bibitem{dpv}
Di Nezza E, Palatucci G, Valdinoci E. Hitchhiker's guide to the fractional Sobolev spaces. Bulletin des Sciences Math\'ematiques, 2012, 136(5): 521-573.

\bibitem{dmp}
Dyachenko S, Marangell R, Pelinovsky D~E. Recurrent bifurcations of stability spectra for steep Stokes waves in a deep fluid. Journal of Nonlinear Waves, 2026, 2: e17.

\bibitem{dp}
Dyachenko S, Pelinovsky D~E. Bifurcations of unstable eigenvalues for Stokes waves derived from conserved energy. Physica D: Nonlinear Phenomena, 2025, 483: 134925.

\bibitem{almost}
Dyachenko S~A, Hur V~M, Silantyev D~A. Almost extreme waves. Journal of Fluid Mechanics, 2023, 955: A17.

\bibitem{quasi}
Dyachenko S~A, Semenova A. Quasiperiodic perturbations of Stokes waves: secondary bifurcations and stability. Journal of Computational Physics, 2023, 492: 112411.

\bibitem{dz}
Dyatlov S, Zworski M. Mathematical Theory of Scattering Resonances. American Mathematical Society, 2019.

\bibitem{fpr}
Fitzpatrick P~M, Pejsachowicz J, Recht L. Spectral flow and bifurcation of critical points of strongly-indefinite functionals. Part I. General theory. Journal of Functional Analysis, 1999, 162(1): 52-95.

\bibitem{fraenkel}
Fraenkel L~E. A constructive existence proof for the extreme Stokes wave. Archive for Rational Mechanics and Analysis, 2007, 183(2): 187-214.

\bibitem{fs}
Frank R~L, Seiringer R. Non-linear ground state representations and sharp Hardy inequalities. Journal of Functional Analysis, 2008, 255(12): 3407-3430.

\bibitem{hmw}
Hunt R, Muckenhoupt B, Wheeden R. Weighted norm inequalities for the conjugate function and Hilbert transform. Transactions of the American Mathematical Society, 1973, 176: 227-251.

\bibitem{iafrati}
Iafrati A, Babanin A, Onorato M. Modulational instability, wave breaking, and formation of large-scale dipoles in the atmosphere. Physical Review Letters, 2013, 110(18): 184504.

\bibitem{kato}
Kato T. Perturbation Theory for Linear Operators. Springer, 1995.

\bibitem{kw}
Kinsey R~H, Wu S. A priori estimates for two-dimensional water waves with angled crests. Cambridge Journal of Mathematics, 2018, 6(2): 93-181.

\bibitem{kob}
Kobayashi K. On the global uniqueness of Stokes' wave of extreme form. IMA Journal of Applied Mathematics, 2010, 75(5): 647-675.

\bibitem{klsd}
Korotkevich A~O, Lushnikov P~M, Semenova A, Dyachenko S~A. Superharmonic instability of Stokes waves. Studies in Applied Mathematics, 2023, 150(1): 119-134.

\bibitem{fourth}
Korotkevich A O, Prokofiev A O. Fourth Branch of Instability of a Stokes Wave and the Dependence of the Corresponding Growth Rate on Nonlinearity. Journal of Experimental and Theoretical Physics Letters, 2026, 123(3): 177-182.

\bibitem{lwy}
Li J, Wu C, Yang S. Velocity evolution in deep water with vorticity. Journal of Differential Equations, 2027, 489: 114868.

\bibitem{lc}
Longuet-Higgins M~S, Cleaver R~P. Crest instabilities of gravity waves. Part 1. The almost-highest wave. Journal of Fluid Mechanics, 1994, 258: 115-129.

\bibitem{lcf}
Longuet-Higgins M~S, Cleaver R~P, Fox M~J~H. Crest instabilities of gravity waves. Part 2. Matching and asymptotic analysis. Journal of Fluid Mechanics, 1994, 259: 333-344.

\bibitem{ld}
Longuet-Higgins M~S, Dommermuth D~G. Crest instabilities of gravity waves. Part 3. Nonlinear development and breaking. Journal of Fluid Mechanics, 1997, 336: 33-50.

\bibitem{fox}
Longuet-Higgins M~S, Fox M~J~H. Theory of the almost-highest wave. Part 2. Matching and analytic extension. Journal of Fluid Mechanics, 1978, 85(4): 769-786.

\bibitem{lt}
Longuet-Higgins M~S, Tanaka M. On the crest instabilities of steep surface waves. Journal of Fluid Mechanics, 1997, 336: 51-68.

\bibitem{map}
Lushnikov P~M, Dyachenko S~A, Silantyev D~A. New conformal mapping for adaptive resolving of the complex singularities of Stokes wave. Proceedings of the Royal Society A: Mathematical, Physical and Engineering Sciences, 2017, 473(2202): 20170198.

\bibitem{mansar}
Mansar A, Turner M~R, Bridges T~J, Dias F. Effect of real-world perturbations on wave breaking due to a sharp-crested superharmonic instability. Water Waves, 2025, 7(1): 159-198.

\bibitem{mcallister}
McAllister M~L, Draycott S, Calvert R, Davey T, Dias F, van den Bremer T~S. Three-dimensional wave breaking. Nature, 2024, 633(8030): 601-607.

\bibitem{melville}
Melville W~K, Matusov P. Distribution of breaking waves at the ocean surface. Nature, 2002, 417(6884): 58-63.

\bibitem{nist}
Olver F~W~J, Lozier D~W, Boisvert R~F, Clark C~W. NIST Handbook of Mathematical Functions. Cambridge University Press, 2010.

\bibitem{pt}
Plotnikov P~I, Toland J~F. Convexity of Stokes waves of extreme form. Archive for Rational Mechanics and Analysis, 2004, 171(3): 349-416.

\bibitem{shar}
Shargorodsky E. An estimate for the Morse index of a Stokes wave. Archive for Rational Mechanics and Analysis, 2013, 209(1): 41-59.

\bibitem{tanaka}
Tanaka M. The stability of steep gravity waves. Part 2. Journal of Fluid Mechanics, 1985, 156: 281-289.

\end{thebibliography}
\end{document}